\documentclass[10pt, a4paper]{amsart}

\usepackage[margin=2.5cm]{geometry}

\usepackage[utf8]{inputenc}
\usepackage[T1]{fontenc}
\usepackage{amssymb}
\usepackage{amsmath}
\usepackage{amsthm}
\usepackage{mathtools}
\usepackage{graphicx}
\usepackage[final]{hyperref}
\usepackage{mathrsfs}
\usepackage{tikz-cd}
\usepackage{xcolor}
\usepackage{enumitem}
\usepackage{tikz}
\usetikzlibrary{patterns,decorations.pathreplacing,arrows.meta,calc}

\usepackage[backend=biber,style=alphabetic]{biblatex}
\renewbibmacro*{doi+eprint+url}{%
  \iffieldundef{doi}
    {%
      \iffieldundef{eprint}
        {\usebibmacro{url+urldate}}
        {\usebibmacro{eprint}}%
    }
    {\printfield{doi}}%
}

\newcommand{\ZZ}{\mathbb{Z}}
\newcommand{\PP}{\mathbb{P}}
\newcommand{\FF}{\mathbb{F}}
\newcommand{\AF}{\mathbb{A}}
\newcommand{\CC}{\mathbb{C}}
\newcommand{\EE}{\mathcal{E}}
\newcommand{\OO}{\mathcal{O}}

\newcommand\restr[2]{{
		\left.\kern-\nulldelimiterspace 
		#1 
		\vphantom{\big|} 
		\right|_{#2} 
}}

\DeclareMathOperator{\Bl}{Bl}

\usepackage{float}

\newtheorem{theorem}{Theorem}
\newtheorem{lemma}[theorem]{Lemma}
\newtheorem{corollary}[theorem]{Corollary}

\newtheorem{remark}[theorem]{Remark}

\newtheorem{proposition}[theorem]{Proposition}

\numberwithin{theorem}{section}

\title{Sarkisov links coming from blowups of $\PP^4$ along smooth surfaces of low degree}
\author{Henrik Wehrheim}
\date{\today}
\address{Henrik Wehrheim, Institut de mathématiques, Université de Neuchâtel, Rue Emile-Argand 11 CH-2000 Neuchâtel}
\thanks{The author acknowledges support by the Swiss National Science Foundation Grant “Birational transformations of higher dimensional varieties” 200020-214999.}

\begin{document}

\begin{abstract}
	We classify all the Sarkisov links of $\PP^4_{\CC}$ resulting from a blowup along a smooth surface of degree at most 8.
\end{abstract}

\maketitle

\section{Introduction}

The Sarkisov program says that every birational map between Mori fibre spaces can be decomposed into Sarkisov links. The dimension 3 case was first proved by Corti in \cite{Corti_1995_Sarkisov_program_3-dim} and the general case by Hacon and McKernan in \cite{Hacon_McKernan_General_Sarkisov_Program}. So in order to understand birational maps better, the study of Sarkisov links is essential. A clear target for such study is the Cremona group $\operatorname{Bir}(\PP^n)$ with recent work on it by Blanc, Lamy and Zimmermann \cite{Blanc_2021}. For Cremona transformations the Mori fibre space considered is $\PP^n / \{ pt \}$. As the beginning and end of any Cremona transformation the study of the Sarkisov links of $\PP^4 / \{ pt \}$ is a natural endeavour. 

Classifications of the Sarkisov links for $\PP^3$ has been done in specific cases. In \cite{Blanc_Lamy_WeakFanoThreefoldsfromspaceCurve} the authors classified the smooth curves in $\PP^3$, by their degree and genus, whose blowup resulted in a weak Fano threefold and simultaneously showed their existence. Based upon this they then found the induced Sarkisov links or their non existence. \cite{Zikas_SarkisovLinksCubicSurface} then extended this to the case of curves contained in cubics, where the blowup is non weak Fano. In a similar spirit to \cite{Blanc_Lamy_WeakFanoThreefoldsfromspaceCurve} we here look at $\PP^4$ over $\CC$ and blowups along smooth surfaces. For those resulting in weak Fano fourfolds we then determine the Sarkisov link if it exists.

In comparison to dimension 3, there are some new phenomena that can appear in dimension 4 not possible in lower dimension. One of them is the existence of flips for Fano varieties. These show up in two of the cases for surfaces of degree 8. Furthermore while in dimension 3 a flip cannot start from a smooth projective variety, this is not the case for smooth Fano varieties of dimension 4. In fact, here the flipping locus will be planes and the flipped locus lines (cf. \cite[Theorem 2.7]{Casagrande_Fano_fourfolds_and_flips}) and the image of the flip stays smooth.

Another phenomenon that can appear is that fibrations appearing as a result of extremal contractions do not need to be equidimensional. Andreatta and Wiśniewski \cite{andreatta1996contractionssmoothvarieties} and Kachi \cite{kachi1995extremalcontractions4dimensionalmanifolds} made detailed descriptions of the possible cases and provided examples for almost all. Here we can present a further example for the case of an isolated reducible fibre of dimension 2 that is made up of two planes intersecting in a point. The example here, unlike the one presented by Andreatta and Wiśniewski, is non toric and, unlike the one in Kachi's work, of relative Picard rank 1.

The most prominent example of a nice Sarkisov link of $\PP^4$ is given in \cite{MR0987759} where we have a quadro-cubic Cremona transformation that in one direct has base locus a quintic elliptic curve and in the other a quintic elliptic scroll. Furthermore it factors as a blowup and blowdown.

A few of the links presented here fall in the category of birational transformations of $\PP^4$ with those, not requiring a flip/flop and whose image is smooth, already discussed in \cite{MR3439695}. So the new found links will be those involving flips/flops, with singular image and/or those resulting in a fibration (i.e. type I  links). The main result of this paper is the classification of Sarkisov links resulting from the blowup of $\PP^4$ along a smooth surface of degree smaller or equal to 8. For this we will describe the link via the diagram
\[
	\begin{tikzcd}
		X \arrow[rightarrow]{d} \arrow[dashrightarrow]{r}{\psi} & X' \arrow[rightarrow]{d} \\
		\PP^4 \arrow[dashrightarrow]{r}{\varphi} & Y
	\end{tikzcd}	
\]
where $X$ is the blowup of $\PP^4$ along a smooth surface $S$, $X'$ another fourfold of Picard rank 2 that we reach through a pseudoisomorphism $\psi$ which is an isomorphism or a composition of flips and/or flops (in our cases at most a flip or a flop) and $Y$ the image of the non small extremal contraction on $X'$. We will call $m \coloneq \dim Y$, $p_a$ the arithmetic genus of $S$ and $g$ the sectional genus.

\begin{theorem} \label{thm:main_theorem}
	Let $S \subset \PP^4$ be a smooth surface of degree $\leq 8$. \\
	If $S$ is non-degenerate and of degree $\leq 7$ or a complete intersection (2,4) or a general member of the types \ref{item:8.1}-\ref{item:8.5}, then $\Bl_S(\PP^4)$ is weak-Fano and $S$ belongs to one the cases of Table \ref{tab:theorem_table}. Moreover the blow-up of $S$ induces a Sarkisov link, whose properties are described in Table \ref{tab:theorem_table}.

	If $S$ is degenerate, then $Bl_S(\PP^4)$ is weak Fano if and only if $\deg S \leq 5$ and the blow-up induces a Sarkisov link if and only if $\deg S \leq 4$, in which case it is in the list of Table \ref{tab:theorem_table}.
\end{theorem}

\begin{table}[H] \label{tab:theorem_table} 
	\begin{tabular}{ l | l || l | l | c | r || c | l | l}
		Label	& $S$ 						& $d$	& $g$	& $p_a$	& $K_X^4$	& $m$ 	& Type 	& $\psi$	\\ \hline
			 	& Plane 					& 1 	& 0		& 0		& 512		& 1 	& I 	& iso		\\
				& (1,2) c.i.				& 2 	& 0		& 0		& 431		& 4 	& II 	& iso 		\\
				& Cubic rational scroll 	& 3 	& 0		& 0		& 351		& 2 	& I 	& iso 		\\
				& (1,3) c.i. 				& 3 	& 1		& 0		& 376		& 4 	& II	& iso		\\
		 		& Veronese 					& 4 	& 0		& 0		& 272		& 3 	& I 	& iso		\\
		 		& (2,2) c.i. 				& 4 	& 1		& 0		& 297		& 1 	& I 	& iso		\\
		 		& (1,4) c.i. 				& 4 	& 3		& 1		& 341		& 4 	& II 	& iso		\\
		 		& Quintic elliptic scroll 	& 5 	& 1		& -1	& 225		& 4 	& II 	& iso		\\
		 		& Castelnuovo 				& 5 	& 2		& 0		& 244		& 4 	& II 	& iso		\\
		 		& Bordiga 					& 6 	& 3		& 0		& 192		& 3 	& I 	& iso		\\
				& (2,3) c.i. 				& 6 	& 4		& 1		& 211		& 4 	& II 	& iso		\\
		(7.1)	& Rational $d=7, g=4$ 		& 7 	& 4		& 0		& 141		& 4 	& II 	& iso		\\
		(7.2)	& Blowup of K3 				& 7 	& 5		& 1		& 160		& 2 	& I 	& iso		\\
		(7.3)	& Minimal elliptic surface 	& 7 	& 6		& 2		& 179		& 4 	& II 	& iso		\\
		(8.1)	& Elliptic conic bundle 	& 8 	& 5		& -1	& 97		& 3 	& I 	& iso		\\
		(8.2)	& Rational $d=8, g=5$ 		& 8 	& 5		& 0		& 91		& 4 	& II 	& flop 		\\
		(8.3)	& Rational $d=8, g=6$ 		& 8 	& 6		& 0		& 116		& 4 	& II 	& flip 		\\
		(8.4)	& Blowup of minimal K3 		& 8 	& 6		& 1		& 110		& 4 	& II 	& iso 		\\
		(8.5)	& Minimal elliptic surface 	& 8 	& 7		& 2		& 129		& 1 	& I 	& flip 		\\
				& (2,4) c.i. 				& 8 	& 9		& 5		& 161		& 4 	& II 	& iso 					 	
		\end{tabular}
		\caption{List of surfaces of degree at most 8 whose blow-up induces a Sarkisov link.}
\end{table}
This is far from an exhaustive list of all possible Sarkisov links that start with the blowup of $\PP^4$ along a smooth surface as it is limited to surfaces of degree 8 or smaller. While there are classifications of smooth surfaces in the projective fourspace for degree 9 (\cite{Aure_Ranestad_ClassificationDeg9}) and degree 10 (\cite{Ranestad_ClassificationDeg10}), the increase in degree allows for more types of surfaces and increases the difficulty of finding the associated links (if they exist). So in order to limit the scope and relative difficulty, we focus here only on the cases of surfaces up to degree 8.

The general strategy we try to deploy here works as follows. Let $S \subset \PP^4$ be our surface and $X$ the blowup of $\PP^4$ along $S$. We write $H$ for the pullback of a general hyperplane and $E$ for the exceptional divisor, furthermore $l$ will denote the pullback of a general line and $f$ a fibre of $E \rightarrow S$. Since $X$ is of Picard rank 2 it is clear that $N^1(X)$ is generated by $H$ and $E$ and $N_1(X)$ generated by $l$ and $f$. In particular the cone of effective curves only has two extremal rays.

For $X$ one of the extremal rays will always be $f$. We then attempt to identify the second extremal ray of $X$ by looking at the possible $n$-secant curves of degree $d$ with maximal $n/d$ (secant adjusted to degree), noted $dl-nf$. If we find such a class of curves we can then look at the map that contracts them $|nH-dE|$, or a multiple thereof to ensure it is basepoint free. If this works we have found our extremal ray and can tell if $X$ is Fano, weak Fano or not.

Now if the extremal contraction is a fibration or divisorial contraction we have found our link (aside from the cases when $X$ is not Fano, where the second extremal contraction being divisorial eliminates the existence of a resulting Sarkisov link, see \cite[Cor. 3.6]{Blanc_2021}). If however the contraction is small we need to use a flip or flop to continue and then search for a new extremal ray. A good candidate for this will be the strict transform of curves on $X$ which have the second highest value for $n/d$. Under specific circumstances (see Lemma \ref{lem:fliplemma}) these will be the second extremal ray on $X^+$ and we can look at their contraction. While this contraction could a priori be once again small, in the cases presented here, at most one flip/flop is necessary.

\textbf{Acknowledgements:} I would like to thank Jérémy Blanc for suggesting this problem to me and his invaluable help throughout. Furthermore I would like to thank Marc Abboud, Fabio Bernasconi, Stéphane Lamy, Quentin Posva, Anne Schnattinger and Sokratis Zikas for all the helpful discussions around the topic.

\section{Surfaces in \texorpdfstring{$\PP^4$}{P4} of low degree}

We assume the base field to be $\CC$.

\subsection{Smooth surfaces up to degree 8}

In this section we list all the smooth surfaces in $\PP^4$ that are not complete intersections and of degree at most 8.

\begin{theorem} \cite[Theorem 2.1]{MR0719493}
	Let $S \subset \PP^4$ be a smooth surface of degree $d \leq 6$. Then $S$ is either a complete intersection or one of the following surfaces:
	\begin{enumerate}
		\item Cubic rational scroll ($d = 3$)
		\item Projection of the Veronese surface ($d=4$)
		\item Quintic elliptic scroll ($d=5$)
		\item Castelnuovo surface ($d=5$)
		\item Bordiga surface ($d=6$)
	\end{enumerate}
\end{theorem}

\begin{remark}
	Here the Castelnuovo surfaces of degree 5 are the blowup of $\PP^2$ along 8 points in general position embedded in $\PP^4$ by the quartics passing through all the points and having multiplicity 2 in the first point. \\
	Similarly the Bordiga surfaces of degree 6 are blowups of $\PP^2$ along 10 points in general position embedded in $\PP^4$ by the quartics passing through all the points.
\end{remark}

\begin{remark}
	As for the quintic elliptic scrolls of degree 5 in $\PP^4$ ,we can construct them as follows.
	Take an elliptic normal curve $(E,\mathcal{O})$ in $\PP^4$ of degree 5 and a point $\epsilon$ of order 2 on $E$. Then a quintic elliptic scroll is given by the union of all lines given by $x$ and $x + \epsilon$ for $x$ on the curve. \\ 
	More relavantly here is the description in terms of liaison. A quintic elliptic scroll is linked to a Veronese surface in $\PP^4$ via a $(3,3)$ complete intersection.
\end{remark}

\begin{theorem} \cite[Theorem 6]{okonek_degree_7_surfaces_1984} \label{thm:degree7classification}
	Let $S \subset \PP^4$ be a smooth surface of degree $7$ that is not a complete intersection. Then $S$ is one of the following types:
	\begin{enumerate}[label=(7.\arabic*), ref=(7.\arabic*)]
		\item\label{item:7.1} $S \simeq \widetilde{\PP}^2(x_0,\ldots,x_{10})$ is the blowup of $\PP^2$ along 11 points $x_i$, whose embedding into $\PP^4$ is given by $\left | 6L - \sum_{i=0}^{5} 2x_i - \sum_{j=6}^{10} x_j \right |$.
		\item\label{item:7.2} $S$ is the blowup of a K3 surface $S_0 \subset \PP^5$ of degree 8 along a point $y_0 \in S_0$. The embedding into $\PP^4$ is given by the projection from $y_0$.
		\item\label{item:7.3} $S$ is an elliptic surface over $\PP^1$, without exceptional curves and Kodaira dimension $\kappa = 1$.
	\end{enumerate}
\end{theorem}

\begin{theorem} \cite[Theorem 0.1]{okonek_degree_8_surfaces_1986} \cite[Proposition 2.1]{ADS_ellitptic_conic_bundle_syzygies} \label{thm:degree8classification}
	Let $S \subset \PP^4$ be a smooth surface of degree 8 that is not a complete intersection. Then $S$ belongs to one of the following types:
	\begin{enumerate}[label=(8.\arabic*), ref=(8.\arabic*)]
		\item\label{item:8.1} \cite{ADS_ellitptic_conic_bundle_syzygies} $S$ is a conic bundle over an elliptic curve $C$ in $\PP^3$ with precisely eight singular fibres which are pairs of $(-1)$-lines $E_i,\tilde{E}_i$ with $E_i \cdot \tilde{E}_i = 1$.
		\item\label{item:8.2} $S \simeq \widetilde{\PP}^2(x_0,\ldots,x_{10})$ is the blowup of $\PP^2$ along 11 points $x_i$, embedded into $\PP^4$ by the linear system $\left | 7L - x_0 - 2\sum_{i=1}^{10} x_i \right |$. $S$ is the projection from a point of a smooth surface in $\PP^5$ of degree 9. [Existence by \cite{MR972397}]
		\item\label{item:8.3} $S \simeq \widetilde{\PP}^2(x_0,\ldots,x_3,y_0,\ldots,y_{11})$ is the blowup of $\PP^2$ along 16 points embedded into $\PP^4$ by the linear system $\left | 6L - 2 \sum_{i=0}^3 x_i - \sum_{i=0}^{11} y_i \right |$. (not very general position, for configuration of points refer to \cite{Catanese_Hulek_Rational_surfaces_containing_plane_curve})
		\item\label{item:8.4} $S$ is the blowup of a minimal K3 surface $S_0 \subset \PP^7$ along a point $y_0 \in S_0$ and projected to $\PP^4$ with the tangential plane at the point $y_0$ as the locus.
		\item\label{item:8.5} $S$ is a minimal elliptic surface over $\PP^1$ with Kodaira dimension $\kappa = 1$
	\end{enumerate}
\end{theorem}

\begin{lemma} \label{lem:linearrelationbundle}
Let $Y \subset \PP^n$ closed, $n,m,r,s \in \mathbb{Z}_{+}$ such that $m \geq r$ and $s \geq r$, $M \in \text{Mat}_{s,m+1}(R)$ where $R$ is the graded ring of $Y$ and all entries of a row in $M$ have the same homogeneous degree such that $\text{rank}(M(y))=r$ for every $y \in Y$ and
\begin{align*}
V = \{(x,y) \in \PP^m \times Y | M(y)x = 0 \}
\end{align*}
with $\pi: V \rightarrow Y$ the second projection.
Then $\pi$ is a $\PP^{m-r}$-bundle.
\end{lemma}

\begin{proof}
Let $y_0 \in Y$. Since $M(y_0)$ has rank $r$, all its $(r+1)\times(r+1)$-minors vanish and there is at least one $r\times r$ submatrix $A$ of $M$ such that the determinant of $A(y_0)$ does not vanish. Now choosing a neigbourhood $U_0$ of $y_0$ in which $A$ is invertible we can write, up to permutation of lines and columns,that
\begin{align*}
M(y) &= 	\begin{bmatrix}
				* & * \\ 
				B(y) & A(y)
			\end{bmatrix} 	& & \forall y \in U_0
\end{align*}
with $\text{det}(A(y)) \neq 0$ and $B(y) \in Mat_{r,m+1-r}(k)$. Meaning that for the homogeneous linear system the first $m+1-r$-coordinates are a maximal set of free coordinates i.e.
\begin{align*}
\text{ker}(M(y)) &\rightarrow \mathbb{A}^{m+1-r} \\ 
(x_0,x_1,\ldots,x_m) & \mapsto (x_0,\ldots,x_{m-r})
\end{align*}
is a linear isomorphism. Since this holds for any $y \in U_0$ we can conclude that
\begin{align*}
\pi^{-1}(U_0) &\rightarrow \PP^{m-r} \times U_0 \\ 
(x,y) &\mapsto ( (x_0,\ldots,x_{m-r}), y)
\end{align*}
is an isomorphism, whose inverse is given by
\begin{align*}
\PP^{m-r} \times U_0 &\rightarrow \pi^{-1}(U_0) \\ 
(x,y) &\mapsto ((x,-A(y)^{-1}B(y)x),y).
\end{align*}
We have thus found a local trivialization of $\pi$ at $y_0$. Since $y_0$ was arbitrary we can cover $Y$ with such $U_0$ making $\pi$ a $\PP^{m-r}$-bundle.
\end{proof}

\begin{lemma}
	\label{lem:restrictionautom}
	Let $Y \subset \PP^n$ be a an irreducible variety not contained in any hyperplane. Then the restriction
	\begin{align} \label{eq:restricitonmapautom}
		& \mathrm{Aut}(\PP^n,Y) \rightarrow \mathrm{Aut}(Y) & \varphi \mapsto \restr{\varphi}{Y}
	\end{align} 
	is injective, where
	\begin{align*}
		\text{Aut}(\PP^n,Y) \coloneq \{ \varphi \in \text{Aut}(\PP^n) \;| \; \varphi(Y) = Y \}.
	\end{align*}
\end{lemma}

\begin{proof}
	Let $\varphi \in \mathrm{Aut}(\PP^n,Y) \subset \mathrm{PGL}_{n+1}$ such that the restriction to $Y$ is the identity. This implies that every point in $Y$ is an eigenvector for the matrix representation of $\varphi$. But the eigenspaces of $\varphi$ in $\PP^n$ are disconnected linear subspaces. Thus $Y$ has to be contained in a single such eigenspace and since $Y$ is nondegenerate we know that this eigenspace must be the entirety of $\PP^n$, making $\varphi$ the identity morphism.
\end{proof}

\begin{remark}
	If all the automorphisms on $Y$ can be represented by elements of $GL_{n+1}$, then the restriction \eqref{eq:restricitonmapautom} becomes bijective.
\end{remark}

\begin{corollary}
	Let $\PP^n \rightarrow \PP^N$ be a Veronese embedding and $Y \subset \PP^N$ the image. Then
	\begin{align*}
		\text{Aut}(\PP^N,Y) \simeq \text{Aut}(\PP^n)
	\end{align*}
\end{corollary}

\section{Anti-canonical self-intersection}

Stéphane Lamy was so kind to show me how to find a formula for $(-K_X)^4$ in the case where $X$ is the blowup of $\PP^4$ along a smooth surface. I will here present the arguments that he relayed to me following \cite[13.6]{EisenbudHarris3264}.

\subsection{Preliminaries}

Let $X$ be a smooth projective variety of dimension $n$ and $A(X)$ the chow group of cycles on $X$ up to rational equivalence. We decompose $A(X) = \bigoplus A^i(X)$ where the $A^i(X)$ are the codimension $i$ cycles in $X$ up to rational equivalence. There is an intersection pairing for i,j
\[
	A^i(X) \times A^j(X) \rightarrow A^{i+j}(X).
\]
The group $A^0(X)$ consists only of multiples of $X$ and $X \in A^0(X)$ is the neutral for the intersection. Elements of $A^n(x)$ correspond to formal sums of points of $X$ and we define for $\alpha = \sum m_i p_i \in A^n(X)$ its degree by $\text{deg}(\alpha) = \sum m_i$.

For a vector bundle $\mathcal{E}$ we denote the chern classes $c_i(\mathcal{E}) \in A^i(X)$ and the total chern class $c(\mathcal{E}) = 1 + c_1(\mathcal{E}) + \ldots + c_n(\mathcal{E})$. If we have a short exact sequence for vector bundles on $X$
\[
	0 \rightarrow \mathcal{E}' \rightarrow \mathcal{E} \rightarrow \mathcal{E}'' \rightarrow 0
\]
then the total chern class is multiplicative $c(\mathcal{E}) = c(\mathcal{E}') c(\mathcal{E}'')$. In particular we get
\begin{align*}
	c_1(\mathcal{E}) &= c_1(\mathcal{E}') + c_1(\EE'') \\ 
	c_2(\mathcal{E}) &= c_1(\EE') c_1(\EE'') + c_2(\EE') + c_2(\EE'')
\end{align*}
for the first two chern classes of $\EE$.

\subsection{General set-up}

Let $Z \subset X$ be smooth varieties and $\pi \colon W \rightarrow X$ the blowup of $X$ along $Z$ with exceptional divisor $E$. Then we have a diagram of the form
\[
	\begin{tikzcd}
		E \arrow[hookrightarrow]{r}{j} \arrow[rightarrow]{d}{\pi_E} & W \arrow[rightarrow]{d}{\pi} \\
		Z \arrow[hookrightarrow]{r}{i} & X
	\end{tikzcd}
\]
where $i \colon Z \hookrightarrow X$ and $j \colon E \hookrightarrow W$ are the natural embeddings. We denote the normal bundle of $Z$ in $X$ as $\mathcal{N} = \mathcal{N}_{Z/X}$ and have $E \simeq \PP \mathcal{N}$. The normal bundle of $E$ in $W$ is then $\mathcal{N}_{E/W} = \mathcal{O}_{\PP \mathcal{N}}(-1)$ and write $\zeta$ for the first chern class of $\mathcal{O}_{\PP \mathcal{N}}(1)$, i.e. $\zeta$ is a general section of the fibration $\PP \mathcal{N} \rightarrow Z$

\begin{proposition} \label{prop:blowupintersection} \cite[Proposition 13.12]{EisenbudHarris3264}
	The chow ring $A(W)$ is generated by $\pi^* A(X)$ and $j_* A(E)$. The intersections are given by
	\begin{align*}
		\pi^* \alpha \cdot \pi^* \beta &= \pi^* (\alpha \beta) && \text{for } \alpha , \beta \in A(X) \\
		\pi^* \alpha \cdot j_* \gamma &= j_* (\gamma \cdot \pi_E^* i^* \alpha) && \text{for } \alpha \in A(X) , \; \gamma \in A(E) \\
		j_* \gamma \cdot j_* \delta &= - j_* (\gamma \cdot \delta \cdot \zeta) && \text{for } \gamma, \delta \in A(E)
	\end{align*}
\end{proposition}

\begin{corollary} \label{cor:blowup_E_squared}
	\[
		E^2 = - j_*(\zeta)
	\]
\end{corollary}

\begin{lemma} \label{lem:first_two_chernclasses}
	The first two chern classes of the normal bundle $\mathcal{N}_{Z/X}$ are
	\begin{align*}
		c_1(\mathcal{N}_{Z/X}) &= -K_X \cdot Z + K_Z \\
		c_2(\mathcal{N}_{Z/X}) &= c_2(T_X) \cdot Z - c_2(T_Z) + K_Z^2 - (K_X \cdot Z) \cdot K_Z.
	\end{align*}
\end{lemma}

\begin{proof}
	From the short exact sequence
	\[
		0 \rightarrow T_Z \rightarrow \restr{T_X}{Z} \rightarrow \mathcal{N}_{Z/X} \rightarrow 0
	\]
	we obtain
	\begin{align*}
		c_1(\restr{T_X}{Z}) &= c_1(\mathcal{N}_{Z/X}) + c_1(T_Z) \\
		c_2(\restr{T_X}{Z}) &= c_2(\mathcal{N}_{Z/X}) + c_2(T_Z) + c_1(\mathcal{N}_{Z/X}) c_1(T_Z).
	\end{align*}
	Using $c_1(T_Z) = -K_Z$, $c_1(\restr{T_X}{Z}) = - K_X \cdot Z$ and $c_2(\restr{T_X}{Z}) = c_2(T_X) \cdot Z$ we then arrive at the result.
\end{proof}

\begin{lemma} \label{lem:zeta_chernclass_relation} \cite[Theorem 9.6]{EisenbudHarris3264}
	If $Z$ has codimension $2$ in $X$, then
	\[
		A(E) \simeq A(Z)[\zeta]/ \left ( \zeta^2 + c_1(\mathcal{N}_{Z/X}) \zeta + c_2(\mathcal{N}_{Z/X}) \right ).
	\]
\end{lemma}

\subsection{Surfaces in \texorpdfstring{$\PP^4$}{P4}}

Now let $Z$ be a smooth surface in $X = \PP^4$.

\begin{lemma}
	The chern classes of the normal bundle $\mathcal{N}_{Z/\PP^4}$ are
	\begin{align*}
		c_1(\mathcal{N}_{Z/\PP^4}) &= 5 H \cdot Z + K_Z \\
		c_2(\mathcal{N}_{Z/\PP^4}) &= 10 H^2 \cdot Z - c_2(T_Z) + K_Z^2 + \restr{5H}{Z} \cdot K_Z
	\end{align*}
	with degrees
	\begin{align*}
		\deg(c_1(\mathcal{N}_{Z/\PP^4})^2) &= 25 \deg(Z) + 10 \deg(K_Z) + K_Z^2 \\
		\deg(c_2(\mathcal{N}_{Z/\PP^4})) &= 10 \deg(Z) + 5 \deg(K_Z) - \chi_{\mathrm{top}}(Z) + K_Z^2
	\end{align*}
\end{lemma}

\begin{proof}
	We apply Lemma \ref{lem:first_two_chernclasses} and use the identities $c_1(T_{\PP^4}) = 5H$, $c_2(T_{\PP^4}) = 10 H^2$, $\deg(c_2(T_Z)) = \chi_{\mathrm{top}}(Z)$ and $\deg(K_Z) = \deg(H \cdot K_Z)$.
\end{proof}

The topological euler characteristic $\chi_{\mathrm{top}}$ in the above formula is related to the holomorphic euler characteristic $\chi(\OO_Z)$ by the formula
\[
	12 \chi(\OO_Z) = K_Z^2 + \chi_{\mathrm{top}}(Z).
\]
We can also use the adjunction formula
\[
	(K_Z + H) \cdot H = 2g-2
\]
where $g$ is the sectional genus, and the formula
\[
	d^2 - 10d - 5 H \cdot K_Z - 2 K_Z^2 + 12\chi(\OO_Z) = 0
\]
for smooth surfaces in $\PP^4$, found for example in \cite[Example A.4.1.3]{hartshorne_algebraic_1977}, to express everything using only degree $d$, sectional genus $g$ and euler characteristic $\chi(\OO_Z)$.

To find the formula for $K_W^4$ we will also need the following two Lemmata

\begin{lemma} \label{lem:push_pull_formula} \cite[Thm. 1.23]{EisenbudHarris3264}
 	Let $f \colon Y \rightarrow X$ be a morphism between smooth projective varieties and $\alpha \in A^k(X)$, $\beta \in A_l(Y)$. Then
 	\[
 		f_* ( f^* \alpha \cdot \beta ) = \alpha \cdot f_* \beta \in A_{l-k}(X).
 	\]
\end{lemma}

\begin{lemma} \label{lem:keyformula} \cite[Prop. 13.6]{EisenbudHarris3264}
	Let $\iota \colon S \rightarrow T$ be an inclusion of smooth projective varieties of codimension $m$ and $\mathcal{N}_{S/T}$ the normal bundle of $S$ in $T$. If $\alpha \in A^a(S)$ and $\beta \in A^b(S)$, then
	\[
		\iota_* \alpha \cdot \iota_* \beta = \iota_* (\alpha \cdot \beta \cdot c_m(\mathcal{N}_{S/T})) \in A^{a + b + 2m}(T)
	\]
\end{lemma}

In our specific case we have by ramification formula that $-K_W = \pi^*(-K_{\PP^4}) - E = 5H - E$, so
\begin{align*}
	(-K_W)^4 	&= (5H)^4 - 4 (5H)^3 \cdot E + 6 (5H)^2 \cdot E^2 - 4 (5H) \cdot E^3 + E^4 \\
				&= 625 H^4 - 500 H^3 \cdot E + 150 H^2 \cdot E^2 - 20 H \cdot E^3 + E^4.
\end{align*}
Now we only need to find expression for the products between $H$ and $E$ to find the formula we seek.

We know that $H^4 = 1$ and $H^3 \cdot E = 0$ since a general line on $\PP^4$ does not intersect $Z$. For the remaining terms recall that $E^2 = -j_*(\zeta)$ i.e. it corresponds to a negative section of $E$ so $\pi^* (E^2) = -Z$. Using $H = \pi^*(H_0)$ and Lemma \ref{lem:push_pull_formula} we then get
\begin{align*}
	\pi_* (H^2 \cdot E^2) = \pi_* (\pi^* H_0^2 \cdot E^2 ) = H_0^2 \cdot (-Z) = - \deg(Z).
\end{align*}
By the same argument as for the case of $E^2$ we can use Lemma \ref{lem:keyformula} to show
\begin{align*}
	E^3 = - j_* (\zeta) \cdot E = j_*(\zeta^2) && E^4 = j_*(\zeta^2) \cdot E = -j_*(\zeta^3)
\end{align*}
which is where we can use the formula
\[
	\zeta^2 = -\pi_E^*c_1(\mathcal{N}_{Z/X}) \cdot \zeta - \pi_E^* c_2(\mathcal{N}_{Z/X})
\]
from Lemma \ref{lem:zeta_chernclass_relation}. We see here that the $c_2$ part is made up of only finitely many fibres so intersection with a general hyperplane of $\PP^4$ would just vanish, which gives us
\[
	\pi_* ( H \cdot E^3 ) = - H_0 \cdot (5H_0 \cdot Z + K_Z) = -5 \deg(Z) - \deg(K_Z).
\]
For the last case we see that
\[
	\zeta^3 = \zeta (-c_1 \zeta - c_2) = c_1^2 \zeta + c_1 c_2 + c_2 \zeta,
\]
where all the Chern classes are in terms of $\mathcal{N}_{Z/X}$, and after pushing onto $Z$ we notice that $c_1 c_2$ vanishes so we are left with
\begin{align*}
	\pi_* E^4 	&= -\pi_* j_* \zeta^3 = - \deg (c_1^2 - c_2) \\
				&= -(25 \deg(Z) + 10 \deg(K_Z) + K_Z^2) + (10 \deg(Z) + 5 \deg(K_Z) + K_Z^2 - \chi_{\mathrm{top}}(Z)) \\
				&= -(15 \deg(Z) + 5 \deg(K_Z) + \chi_{\mathrm{top}}(Z)).
\end{align*}
Putting all the parts together we arrive at
\begin{align*}
	(K_W)^4 	&= 625 - 150 \deg(Z) + 20 (5 \deg(Z) + \deg(K_Z)) - (15 \deg(Z) + 5 \deg(K_Z) + \chi_{\mathrm{top}}(Z)) \\
				&= 625 - 65 \deg(Z) + 15 \deg(K_Z) - \chi(Z).
\end{align*}
In terms of sectional genus $g$, degree $d$ of the surface and holomorphic euler characteristic $\chi(\OO_Z)$ we get
\begin{align*}
	H^4 &= 1 \\
	H^3 \cdot E &= 0 \\
	H^2\cdot E^2 &= - d \\
	H \cdot E^3 &= -5d - (2g - 2 - d) = 2 - 4d - 2g \\
	E^4 &= -\left(15d + 5(2g-2-d) + \left(12 \chi(\OO_Z) - \left ( \frac{d(d-5)}{2} - 5(g-1) + 6\chi(\OO_Z) \right ) \right ) \right ) \\
	&= \frac{d(d-25)}{2} -15(g-1) - 6 \chi(\OO_Z)
\end{align*}
which combined yields
\[
	(K_W)^4 = 625 + \frac{d(d-165)}{2} + 25(g-1) - 6 \chi(\OO_Z).
\]

\subsection{\texorpdfstring{$K^4$}{K4} for our blowups along surfaces}

Using the numeric invariants for the surfaces from \cite{MR0719493}, \cite{okonek_degree_7_surfaces_1984}, \cite{okonek_degree_8_surfaces_1986} and \cite{ADS_ellitptic_conic_bundle_syzygies} we can calculated the intersections of $H$ and $E$ as well as $K_W^4$ for all the blowups along surfaces we will treat here. Table \ref{tab:numericinvariants} shows the corresponding values for all the surfaces considered here.

\begin{table}[H] \centering
	\begin{tabular}{| l | l || c | c | c || c | c || c|} \hline
		Type 	& Surface $Z$ 						& $d$ & $g$ & $\chi(\OO_Z)$ & $HE^3$& $E^4$ & $K_W^4$ \\ \hline
					& Plane 									& 1 	& 0 	& 1 						& -2 		& -3 		& 512 		\\
					& (1,2) c.i.							& 2 	& 0 	& 1 						& -6 		& -14 	& 431			\\
					& cubic rational scroll 	& 3 	& 0 	& 1 						& -10		& -24		& 351 		\\
					& (1,3) c.i.							& 3 	& 1 	& 1 						& -12 	& -39		& 376 		\\
					& Veronese 								& 4 	& 0 	& 1 						& -14 	& -33		& 272 		\\
					& (2,2) c.i								& 4 	& 1 	& 1 						& -16		& -48		& 297 		\\
					& (1,4) 									& 4 	& 3 	& 2 						& -20		& -84		& 341 		\\
					& Quintic elliptic scroll & 5 	& 1 	& 0 						& -20		& -50		& 225 		\\
					& Castelnuovo 						& 5 	& 2 	& 1 						& -22		& -71		& 244 		\\
					& (1,5) c.i.							& 5 	& 6 	& 5 						& -30		& -155	& 320 		\\
					& Bordiga 								& 6 	& 3 	& 1 						& -28		& -93		& 192 		\\
					& (2,3) c.i.							& 6 	& 4 	& 2 						& -30		& -114	& 211 		\\
					& (1,6) c.i.							& 6 	& 10 	& 11 						& -42		& -258	& 307 		\\
		(7.1)	& Rational $d=7,g=4$			& 7 	& 4 	& 1 						& -34		& -114	& 141 		\\
		(7.2)	& Blowup of K3						& 7 	& 5 	& 2 						& -36		& -135	& 160 		\\
		(7.3)	& Minimal elliptic				& 7 	& 6 	& 3 						& -38		& -156	& 179 		\\
					& (1,7) c.i.							& 7 	& 15 	& 21 						& -56		& -399	& 296 		\\
		(8.1)	& Elliptic conic bundle		& 8 	& 5 	& 0 						& -40		& -128	& 97 			\\
		(8.2)	& Rational $d=8, g=5$			& 8 	& 5 	& 1 						& -40		& -134	& 91 			\\
		(8.3)	& Rational $d=8,g=6$			& 8 	& 6 	& 1 						& -42		& -149	& 116 		\\
		(8.4)	& Blowup of minimal K3		& 8 	& 6 	& 2 						& -42		& -155	& 110 		\\
		(8.5)	& Minimal elliptic				& 8 	& 7 	& 3 						& -44		& -176	& 129 		\\
					& (2,4) c.i.							& 8 	& 9 	& 6 						& -48		& -224	& 161 		\\
					& (1,8) c.i.							& 8 	& 21 	& 36 						& -72		& -584	& 281 		\\ \hline
	\end{tabular}
	\caption{Numeric invariants for the surfaces and the intersections of $H$ and $E$ as well as $K_W^4$}
	\label{tab:numericinvariants}
\end{table}

\section{General set-up}

In the following we assume the base field to be the complex numbers $\CC$.  We choose $S$ to be a smooth surface in $\PP^4$, $\pi \colon X \rightarrow \PP^4$ to be the blowup of $\PP^4$ along $S$ and $Y$ to be the image of the contraction $\eta$ of $X$'s second extremal ray. This leaves us with the following diagram:
\[
	\begin{tikzcd}
		& X \arrow[dl,rightarrow,swap, "\pi"] \arrow[dr,rightarrow, "\eta"] & \\ 
		\PP^4 \arrow[rr,dashrightarrow,"\varphi"] & & Y.
	\end{tikzcd}
\]
If $\eta$ is a small contraction we write $\psi \colon X \dashrightarrow X^+$ for pseudoautomorphism that is the chain of flips/flops until we have an extremal contraction that is divisorial or a fibration. By abuse of notation we will also write $\eta \colon X^+ \dashrightarrow Y$ so in general have the diagram
\[
	\begin{tikzcd}
		X \ar{d}{\pi} \ar[dashrightarrow]{r}{\psi} & X^+ \ar{d}{\eta} \\
		\PP^4 \ar[dashrightarrow]{r}{\varphi} & Y.
	\end{tikzcd}
\]
As Sarkisov link here we will here refer to either $\varphi$, if it is birational, or to $\psi \circ \pi^{-1}$ if $\eta$ is a Mori fiber space. In any case, we only observe links of type I or II here due to construction.

Furthermore, $X$ is of Picard-rank 2 so
\begin{align*}
	N^1(X) &= \ZZ H \oplus \ZZ E \\
	N_1(X) &= \ZZ l \oplus \ZZ f
\end{align*}
are the divisors and 1-cycles up to numerical equivalence. Here $H$ is the pullback under $\pi$ of a general hyperplane in $\PP^4$, $E$ is the exceptional divisor of $\pi$, $l$ the pullback of a general line and $f$ a fibre in the exceptional locus. In cases where multiple blowups are involved, subscripts for $E$ and $f$ will be used to indicate which blowup they belong to, e.g. $E_S$ and $f_S$ for exceptional divisor and fibre over $S$. Since we only consider blowups of smooth varieties along smooth centers we have $f \cdot E = -1$, $l \cdot H = 1$, $f \cdot H = 0$, $l \cdot E = 0$.

By the ramification formula we know that $-K_X = 5H - E$. Also, since $X$ is of Picard rank 2, the cone of effective curves $\overline(NE(X))$ is spanned by two extremal rays, one of which is the fibre $f$. Thus the second extremal ray $c_r$ is of the form $dl - nf$, where $d,n \in \ZZ_{>0}$. In particular
\[
	(dl-nf) \cdot (-K_X) = 5d - n
\]
so by Kleiman's criterion, $X$ is not Fano if $n/d \geq 5$.

\section{Complete Intersections}

We study here blow-ups of complete intersections of two hypersurfaces. The cases of $(1,d)$ is simple and done in Lemmata \ref{lem:plane_case} and \ref{lem:degenerate_case}. They correspond to the degenerate cases of Theorem \ref{thm:main_theorem}. For more results on blow-ups of degenerate subvarieties and their Sarkisov links see \cite{Campo_Guerreiro_Paemurru_Blowups_of_degenerate_subvarieties}.

\begin{lemma} \label{lem:plane_case}
	Let $S$ be a plane. Then $X$ has an extremal ray given by 1-secants to $S$, $X$ is Fano and the Sarkisov link is to $X \rightarrow \PP^1$ a $\PP^3$-bundle.
\end{lemma}

\begin{proof}
	Up to isomorphism we can assume that $S = \{x_0 = 0,x_1 = 0 \}$ making $X = \{ (x,y) \in \PP^4 \times \PP^1 | x_0 y_1 = x_1 y_0 \}$. Contraction of the 1-secants to $S$ then just give us the projection to the second coordinate, which is a $\PP^3$-bundle.
\end{proof}

\begin{lemma} \label{lem:degenerate_case}
	Let $S$ be a smooth complete intersection of type $(1,e)$ where $2 \leq e$. Then $X$ has an extremal ray given by $e$-secants to $S$ and
	\begin{enumerate}
		\item if $e \leq 4$, then the blowup $X$ is Fano and the Sarkisov link is a birational map $\PP^4 \dashrightarrow Y \subset \PP^N$ given by the hypersurfaces of degree $e$ containing $S$, where $N = \binom{4+e-1}{4}$ and $Y$ is the cone over a Veronese embedding intersected with quadrics (in the case $e=2$ only one quadric).
		\item if $e \geq 5$, then the blowup $X$ is not Fano (but weak Fano if $e=5$) and there does not exist a Sarkisov link.
	\end{enumerate}
\end{lemma}

\begin{proof}
	Any line in the hyperplane containing $S$ not contained in $S$ is an $e$-secant. The extremal rays on $X$ are $f$ and $l-ef$ with $-K_X \cdot (l-ef) = 5 - e$.

	If $e \leq 4$, the intersection is positive and by Kleiman's criterion we can conclude that $X$ is Fano. Furthermore the contraction of $l-ef$ is given by the hypersurfaces of degree $e$ containing $S$ and we arrive at a birational map $\varphi \colon \PP^4 \dashrightarrow Y \subset \PP^N$ as the Sarkisov link. Up to automorphism we can assume that the hyperplane is $\{ x_0 = 0 \}$ and the other polynomial $f_e \in \mathbb{C}[x_1,\ldots,x_4]_e$ giving us a representation for $\varphi$
	\begin{align*}
		\varphi \colon \PP^4 & \dashrightarrow Y \subset \PP^N \\ 
		[x_0:\ldots:x_4] & \mapsto [\frac{f_e}{x_0}: b_1 : \ldots : b_N]
	\end{align*}
	where the $b_i$ form a basis of $\mathbb{C} [x_0,\ldots,x_4]_{e-1}$. Thus $Y$ as the closure of the image of $\varphi$ is given by a cone over a Veronese fourfold intersected by quadric hypersurface. Furthermore this shows that $\varphi$ is birational.

	If $e \geq 5$, the intersection is non-positive, $X$ is not Fano and only if $e=5$ is it weak Fano. Also the union of all the lines corresponding to $l-ef$ is exactly the hyperplane containing $S$ and therefore has codimension 1 in $X$. Yet if $X \rightarrow Y \rightarrow \{ pt \}$ were a rank 2-fibration, then by \cite[Corollary 3.6 (2)]{Blanc_2021} the union of these curves would have at least codimension 2, which is a contradiction. So this case cannot result in a Sarkisov link.
\end{proof}

\begin{lemma}
	Let $S$ be a smooth complete intersection of two quadrics in $\PP^4$. Then the blowup $X$ has an extremal ray given by 2-secants to $S$, $X$ is Fano and the Sarkisov link is to a Mori fiber space $X \rightarrow \PP^1$ whose fibers are strict transforms of quadric hypersurfaces of $\PP^4$.
\end{lemma}

\begin{proof}
	Since $S$ in $\PP^4$ is a complete intersection of two quadrics a line, not contained in the surface, has at most 2 intersection points with $S$. This coupled with the fact that quadrics in $\PP^4$ are the union of their lines, we get that there are 2-secants which are not contained in the surface. These give us the other extremal ray $l-2f$ in the blowup $X$. Contracting these gives us the map to $\PP^1$. We check with Kleiman's criterion that $X$ is indeed Fano.
\end{proof}

\begin{lemma}
	Let $S$ be a smooth complete intersection of a quadric and a cubic in $\PP^4$. Then the blowup $X$ has an extremal ray given by the 3-secants to $S$, $X$ is Fano and the Sarkisov link is a birational map $\PP^4 \dashrightarrow Y$ given by the cubics containing $S$, where $Y$ is a singular cubic hypersurface of $\PP^5$.
\end{lemma}

\begin{proof}
	See \cite[Lemma 2]{MR3439695}.
\end{proof}

\begin{lemma}
	Let $S$ be a smooth complete intersection of a quadric and a quartic in $\PP^4$. Then the blowup $X$ has an extremal ray given by the 4-secants to $S$, $X$ is Fano and the Sarkisov link is a birational map $\PP^4 \dashrightarrow Y$ given by the quartics containing $S$, where $Y$ is a fourfold cut out by quadrics in $\PP^{15}$ singular in a point. 
\end{lemma}

\begin{proof}
	We write $Q_2$ and $Q_4$ for the quadric and quartic respectively. Because $S$ is cut out by polynomials of degree at most $4$ we know that there are at most $4d$-secant curves of degree $d$. As a quadric hypersurface in $\PP^4$ is spanned by the lines it contains and each such line $l$ intersects $Q_4$ in 4 points (counted with multiplicity), we have the existence of 4-secant lines. The contraction of $l-4f$ given by the divisor $|4H - E|$ gives us the diagram
	\[
		\begin{tikzcd}
			& X \arrow{dr} \arrow{dl} \\
			\PP^4 \arrow[dashrightarrow]{rr}{\varphi} & & Y \subset \PP^{15}
		\end{tikzcd}
	\]
	where $\varphi \colon \PP^4 \dashrightarrow Y$ can be given by $x \mapsto [b_0 q_2: \ldots : b_{14} q_2 : q_4]$ with $b_0,..,b_{14}$ basis of $\CC [x_0, \ldots , x_4]_2$ and $Q_2 = V(q_2)$, $Q_4 = V(q_4)$. The quadrics cutting out $Y$ can be found by the Veronese type relations on the first 15 coordinates and replacing the $b_i$ in $q_2$, $q_4$ by $y_i$ to get $y_{15} b_2(y_0,\ldots,y_{14}) = b_4(y_0,\ldots,y_{14})$ which is a degree 2 polynomial on $\PP^{15}$ that is not singular in the point $[0:\ldots:0:1]$. Since $Y$ has codimension 11 in $\PP^{15}$ and all the equations cutting it out except one are singular in the point $[0:\ldots:0:1]$, we can conclude that $Y$ is indeed singular in this point.
\end{proof}

\section{Degrees 3 through 6}

\subsection{Cubic rational scroll}

\begin{lemma}
	Let $S$ be a smooth cubic rational scroll in $\PP^4$. Then $X$ has an extremal ray given by 2-secants to $S$, $X$ is Fano and the Sarkisov link is to a Mori fiber space $X \rightarrow \PP^2$ which is a $\PP^2$-bundle.
\end{lemma}

\begin{proof}
	We can construct $S$ by taking the blowup $\mathbb{F}_1$ of $\PP^2$ in a point and embedding this into $\PP^4$ by $|2L-E|$ where $L$ is a general line and $E$ the exceptional divisor. Here we will describe $\mathbb{F}_1$ as the quotient of $\left( \mathbb{A}^2 \setminus 0 \right)^2$ by $(\mathbb{C}^*)^2$ through $(x,y;u,v) \sim (\lambda x , \mu^{-1} \lambda y; \mu u, \mu v)$ for $\lambda,\mu$ in $\mathbb{C}^*$. Up to automorphism of $\PP^4$ we can assume that the embedding is given by
	\begin{align*}
		\mathbb{F}_1 &\rightarrow \PP^4 \\ 
		[x:y;u:v] &\mapsto [ux:vx:u^2y:uvy:v^2y]
	\end{align*}
	and can find for its image $S$
	\begin{align*}
		S= V_{\PP^4}(x_0x_3-x_1x_2,x_0x_4-x_1x_3,x_2x_4-x_3^2).
	\end{align*}
	We can check that all automorphims of $\mathbb{F}_1$ translate to automorphisms of $\PP^4$ which fix $S$ by the following formula
	\begin{align*}
		[x,y;u:v] \mapsto [x + y*(\alpha u + \beta v), y]
	\end{align*}

	Moreover by Lemma \ref{lem:restrictionautom}, these are all automorphimsm of $\PP^4$ fixing $S$, so we arrive at
	\begin{align*}
		\mathrm{Aut}(\PP^4,S) = \left\{
		\begin{pmatrix}
			a & b & a \alpha & (a \beta + b \alpha) & b \beta \\
			c & d & c \alpha & (c \beta + d \alpha) & d \beta \\
			0 & 0 & a^2 & 2ab & b^2 \\
			0 & 0 & a c & ad+bc & bd \\
			0 & 0 & c^2 & 2cd & d^2
		\end{pmatrix}
		\middle| \; \alpha, \beta \in k, \;
		\begin{pmatrix}
			a & b \\ c & d
		\end{pmatrix}
		\in \text{GL}_2
		\right\}.
	\end{align*}
	Since $S$ is the locus of three quadrics and not a hyperplane we have 2-secants and any curve $C$ intersecting $S$, that is not contained, has at most $2 \cdot \text{deg}(C)$ intersections (counted with multiplicity). Thus the blowup $X$ has $f$ and $l-2f$ as extremal rays, implying by Kleiman's criterion that $X$ is Fano, and the contractions of each of the extremal rays give us the diagram
	\[
	\begin{tikzcd}	
		& X \arrow[dl, "\pi"] \arrow[dr, "|2H-E|"] &  \\
		\mathbb{P}^4 \arrow[rr, dashrightarrow, "\varphi"] & & \mathbb{P}^2
	\end{tikzcd}
	\]
	where $\varphi$ is given by the quadrics containing $S$. The action of $\text{Aut}(\PP^4,S)$ translates via the diagram to automorphisms on $\PP^2$ which up to choice of $\varphi$ can be described as
	\begin{align*}
		G = \left \{ 
			\begin{pmatrix}
			a & b & (a \beta - b \alpha) \\
			c & d & (d \alpha - c \beta) \\
			0 & 0 & (ad-bc)
			\end{pmatrix}
			\middle | \; \alpha, \beta \in k, \;
			\begin{pmatrix}
				a & b \\ c & d
			\end{pmatrix}
			\in \text{GL}_2 \right \}.
	\end{align*}
	We also find a representation of $X$
	\begin{align*}
		X = \left \{ (x,y) \in \PP^4 \times \PP^2 \, \middle| \, x_3 y_0 - x_2 y_1 + x_0 y_2 = 0 , \, x_4 y_0 - x_3 y_1 + x_1 y_2 = 0 \right \}
	\end{align*}
	which by Lemma \ref{lem:linearrelationbundle} makes the second projection a $\PP^2$-bundle.
\end{proof}

\subsection{The Veronese surface}

\begin{lemma}
	Let $V$ be the Veronese surface in $\PP^5$. Then up to automorphism of $\PP^5$ there is only one projection $\iota$ from a point outside $V$ such that $S\coloneq \iota(V)$ is smooth.
\end{lemma}

\begin{proof}
	Up to isomorphism we can choose the Veronese embedding to be given as follows
	\begin{align*}
		\PP^2 \simeq \PP(\mathbb{C}[x,y,z]_1) &\rightarrow \PP(\mathbb{C}[x,y,z]_2) \simeq \PP^5 \\
		P &\mapsto P^2
	\end{align*}
	which on the space of coefficients translates to
	\[
		[a_0:a_1:a_2] \rightarrow [a_0^2:2a_0a_1:a_1^2:2a_0a_2:2a_1a_2:a_2^2].
	\]
	Now since we want to look at the projection of this surface from a point outside, we look at the automorphisms of $V$ in $\PP^5$. The translation of $\text{Aut}(\PP(\mathbb{C}[x,y,z]_1)) = \text{PGL}_3$ to $\PP(\mathbb{C}[x,y,z]_2)$ via the embedding gives us base changes of the quadratic forms. We are left with three orbits
	\[
		x^2,xy,xz-y^2
	\]
	where the first one is simply the Veronese surface. As we want to project from a point outside of $V$, there are only two cases to consider, $xy$ and $xz-y^2$. \\

	\textbf{1. Case:} Projection from $xy$

	After projection the map from $\PP^2$ is given by
	\begin{align*}
		[a_0:a_1:a_2] \mapsto [a_0^2:a_1^2:2a_0a_2:2a_1a_2:a_2^2]
	\end{align*}
	which is a birational map, thus implying that the projection is birational as well.
	The plane in $\PP^5$ given by
	\begin{align*}
		a x^2 + b y^2 + c (x+y)^2 & & [a:b:c] \in \PP^2
	\end{align*}
	contains $xy$ and is contracted to a line under the projection. Furthermore its intersection with the Veronese surface is a conic of $\PP^5$. By \cite[Proposition V.5.3]{hartshorne_algebraic_1977} if the image in $\PP^4$ were smooth, then the projection would be a composition of blowups. However the projection is a 2 to 1 map on the conic which is mapped to a line. This is not possible under a sequence of blowups.\\

	\textbf{2. Case:} Projection from $xz-y^2$ 

	Then the map from $\PP^2$ to the surface $S$ after projection is given by
	\begin{align*}
		[x:y:z] \mapsto [x^2:2xy:y^2+2xz:2yz:z^2]
	\end{align*}
	whose inverse can be described by
	\begin{align*}
		[w_0:w_1:w_2:w_3:w_4] \mapsto
										\begin{cases}
											[w_0^2:\frac{1}{2}w_0w_1:\frac{1}{2}w_0w_2-\frac{1}{8}w_1^2] \\ 
											[\frac{1}{2}w_1w_2-w_0w_3:w_2^2-w_1w_3-4w_0w_4:\frac{1}{2}w_2w_3-w_1w_4] \\ 
											[\frac{1}{2}w_2w_4-\frac{1}{8}w_3^2:\frac{1}{2}w_3w_4:w_4^2]
										\end{cases}
	\end{align*}
	which is defined on the whole surface making it an isomorphism. Thus the surface $S$ is smooth.
\end{proof}

\begin{remark}
	We will call the smooth projection of the Veronese surface in $\PP^5$ the Veronese surface in $\PP^4$.
\end{remark}

\begin{lemma} \label{lem:veronese3secants}
	The Veronese surface $S$ in $\PP^4$ has 3-secant lines, but no $e$-secant lines with $e \geq 4$.
\end{lemma}

\begin{proof}
	Under $\pi$, lines in $\PP^4$ pull back to planes through the projection point in $\PP^5$. To bound the number of intersections between a line and $S$ we look at planes $F$ in $\PP^5$ with at least three intersection points with $V$. Up to coordinate change we can assume these three points are one of two cases
	\begin{enumerate}
		\item $x^2, y^2, (x+y)^2$
		\item $x^2, y^2, z^2$
	\end{enumerate}
	depending on whether their preimages in $\PP^2$ are collinear or not. The first case does not appear since we are projecting from a rank 3 quadratic form and the plane generated by the first case does not contain any. Thus we only need to look at the second case. If we look at lines through two of the three points $x^2,y^2,z^2$ they can not intersect $V$ a third time since we can represent them by
	\[
		\lambda x^2 + \mu y^2
	\]
	whose discriminant only vanishes for $\lambda = 0$ or $\mu = 0$. Thus the three points $x^2,y^2,z^2$ span the plane $F$. $F$ can then be investigated for further intersection points.

	We have
	\[
		F = \{ \alpha x^2 + \beta y^2 + \gamma z^2 | \alpha, \beta, \gamma \in k \}
	\]
	and we see here that if $\alpha, \beta, \gamma$ are all nonzero, the polynomial
	\[
		\alpha x^2 + \beta y^2 + \gamma z^2
	\]
	is irreducible. And if either of them vanishes we are on a line between two points, which as discussed before do not contain another intersection point. Since any line through two squares does not contain any rank 3 quadratic forms and therefore neither the point of projection, we know that the projection is bijective and that the image of $F$ under projection is indeed a 3-secant.
\end{proof}

These 3-secants will give us an extremal ray in the blowup, because $S$ is an intersection of cubics.

\begin{lemma} \label{lem:sarkisovlinkveronese}
	Let $S$ be the smooth projection of the Veronese surface in $\PP^5$ to $\PP^4$. Then $X$ has an extremal ray given by 3-secants to $S$, $X$ is Fano and the Sarkisov link is to a Mori fiber space $X \rightarrow V_5$ whose fibers are $\PP^1$ and its image $V_5$ the quintic del Pezzo threefold. Furthermore, the Sarkisov link is $\text{PGL}_2$ equivariant.
\end{lemma}

\begin{proof}
	We can construct $S$ and its automorphisms explicitly by looking at the Veronese surface $V$ in $\PP^5$ and the automorphisms fixing the point of projection.

	By Lemma \ref{lem:restrictionautom} the automorphisms of $\PP(k[x,y,z]_2)$ sending $V$ to itself are just $\mathrm{PGL}_3$ which turn out to be the polynomial base changes. The point of projection is a smooth conic and fixing it under base change leaves us by Lemma \ref{lem:restrictionautom} with a $\mathrm{PGL}_2$ action which on $\PP^2 \simeq \PP(k[u,v]_2)$ acts as polynomial base change.

	Explicitly, if we now project the surface $V$ to $\PP^4$ we arrive at the map
	\begin{align*}
	\PP^2 &\rightarrow \PP^4 \\ 
	[x_0:x_1:x_2] &\mapsto [x_0^2:2x_0x_1:x_1^2+2x_0x_2:2x_1x_2:x_2^2]
	\end{align*}
	which conveniently can be represented as
	\begin{align*}
	\PP(k[u,v]_2) &\rightarrow \PP(k[u,v]_4) \\ 
	P &\mapsto P^2.
	\end{align*}
	The image of this map is now our smooth surface $S$ in $\PP^4$ and by this map we get a $\text{PGL}_2$-action on $S$ which extends to an action on $\PP^4 \simeq \PP(k[u,v]_4)$ that is once again a polynomial base change. 

	The equations defining $S$ in $\PP^4$ come out to be
	\begin{align*}
	f_0 &\coloneq x_{1}^{3} - 4 x_{0} x_{1} x_{2} + 8 x_{0}^{2} x_{3} \\ 
	f_1 &\coloneq 2 x_{1}^{2} x_{2} - 8 x_{0} x_{2}^{2} + 4 x_{0} x_{1} x_{3} + 32 x_{0}^{2} x_{4} \\ 
	f_2 &\coloneq 5 x_{1}^{2} x_{3} - 20 x_{0} x_{2} x_{3} + 40 x_{0} x_{1} x_{4} \\ 
	f_3 &\coloneq - 20 x_{0} x_{3}^{2} + 20 x_{1}^{2} x_{4} \\ 
	f_4 &\coloneq - 5 x_{1} x_{3}^{2} + 20 x_{1} x_{2} x_{4} - 40 x_{0} x_{3} x_{4} \\ 
	f_5 &\coloneq - 2 x_{2} x_{3}^{2} + 8 x_{2}^{2} x_{4} - 4 x_{1} x_{3} x_{4} - 32 x_{0} x_{4}^{2} \\
	f_6 &\coloneq - x_{3}^{3} + 4 x_{2} x_{3} x_{4} - 8 x_{1} x_{4}^{2}
	\end{align*}
	which are all cubics, thus the existence of 3-secant lines from Lemma $\ref{lem:veronese3secants}$ implies that the blowup $X$ has extremal rays $f$ and $l-3f$.
	Using Kleiman's criterion we see that $X$ is Fano and the diagram for the link is of the form
	\begin{equation*}
	\begin{tikzcd}
	& X \arrow[dl, rightarrow, "\pi"] \arrow[dr,rightarrow, "|3H-E|"] & \\ 
	\PP^4 \arrow[rr,dashrightarrow, "\varphi"] & & \PP^n
	\end{tikzcd}
	\end{equation*}
	with $\varphi$ given by the cubics containing $S$.
	A possible representation of $\varphi$ is given by
	\begin{align*}
	\varphi & \colon \PP^4 \dashrightarrow \PP^6 & x \mapsto [f_0:\ldots:f_6].
	\end{align*}
	We can then use $\varphi$ to translate the $\mathrm{PGL}_2$-action to the image. Where we arrive at
	\begin{align} \label{eq:PGL2actiononP6}
	\text{PGL}_2 \times \PP(\mathbb{C}[u,v]_6) & \rightarrow \PP(\mathbb{C}[u,v]_6) & (A , P(u,v)) \mapsto P(A(u,v))
	\end{align}
	as its action on $\PP(\mathbb{C}[u,v]_6) \simeq \PP^6$.

	We can also determine the equations defining the blowup $X \subset \PP^4 \times \PP^6$ which come down to
	\begin{align*}
	X = \left\{ (x,y) \in \PP^4 \times Y \middle| M(y)x = 0 \right\}
	\end{align*}
	where
	\begin{align*}
	M = 	\begin{bmatrix}
			0 & 0 & 10 y_{6} & -5 y_{5} & 4 y_{4} \\
			0 & 5 y_{6} & 0 & -y_{4} & 2 y_{3} \\
			20 y_{6} & 0 & 0 & -y_{3} & 4 y_2 \\
			0 & 5 y_{5} & -2 y_{4} & 0 & 4 y_{2} \\
			0 & y_{4} & -y_{3} & y_{2} & 0 \\
			10 y_{5} & 0 & -y_{3} & 0 & 10 y_{1} \\
			4 y_{4} & 0 & -2 y_{2} & 5 y_{1} & 0 \\
			4 y_{4} & -y_{3} & 0 & 0 & 20 y_{0} \\
			2 y_{3} & -y_{2} & 0 & 5 y_{0} & 0 \\
			4 y_{2} & -5 y_{1} & 10 y_{0} & 0 & 0
			\end{bmatrix}
	\end{align*}
	and $Y \subset \PP^6$ is the vanishing set of the polynomials
	\begin{align*}
	2 y_{4}^{2} - 5 y_{3} y_{5} + 10 y_{2} y_{6} \\ 
	y_{3} y_{4} - 5 y_{2} y_{5} + 25 y_{1} y_{6} \\ 
	y_{3}^{2} - 2 y_{2} y_{4} + 50 y_{0} y_{6} \\ 
	y_{2} y_{3} - 5 y_{1} y_{4} + 25 y_{0} y_{5} \\ 
	2 y_{2}^{2} - 5 y_{1} y_{3} + 10 y_{0} y_{4}.
	\end{align*}
	For $y \in Y$ we can check that $M(y)$ has rank $3$. As the requirements for the Lemma \ref{lem:linearrelationbundle} are fulfilled we can conclude that $X \rightarrow Y$ is a $\PP^1$-bundle.

	So $Y$ is a threefold and contains $\varphi([1:0:0:0:1]) = [0:1:0:0:0:-1:0]$ which corresponds to the point $uv(u^4-v^4)$ in $\PP(k[u,v]_6)$. Using the $\text{PGL}_2$-action \eqref{eq:PGL2actiononP6} and \cite[Lemma 1.5]{MR726439} we see that $Y$ is the closure of the $\text{PGL}_2$-orbit of $uv(u^4-v^4)$. This is a smooth rational Fano threefold of degree 5, see also \cite[Theorem 5.1.1]{Kuznetsov_2018} and \cite[Chapter 7]{MR3444095}.
\end{proof}

\begin{remark} \label{rem:numberofveronesesurfacesinP4}
	In the proof we found that a $\text{PGL}_2$ action gave us the automorphism group of the Veronese surface and it extended to a subgroup of the $\text{PGL}_5$ action on $\PP^4$. Thus there is a bijection between $\text{PGL}_5/\text{PGL}_2$ and the smooth Veronese surfaces in $\PP^4$.
\end{remark}

\begin{remark}
	There is a special type of cubic threefold in which a Veronese surface of $\PP^4$ is contained. It is a 10-nodal threefold (also called Segre cubic primal) and indeed by the following Lemma a general cubic threefold containing a given Veronese surface is of this type. Following the description in \cite{dolgachevNodalCubics}, any such threefold $C$ can be described via a map $\PP^3 \dashrightarrow \PP^4$ given by the quadrics passing through 5 points $p_1, \ldots ,p_5$ in general position,
	\[
		\begin{tikzcd}
			X \ar{dr}{|2H-E_1-\ldots -E_5|} \ar{d} & \\
			\PP^3 \ar[dashrightarrow]{r} & C \subset \PP^4
		\end{tikzcd}
	\]
	where $X \rightarrow \PP^3$ is the blowup along the five points. The images of planes $H$ that do not intersect any of the points then become smooth surfaces of degree 4 and since they are not contained in any hyperplane, they need to be Veronese surfaces.
	Furthermore any line on $C$ comes from one of 4-types of curves on $X$:
	\begin{itemize}
		\item Lines through one point $p_i$
		\item Conics through 3 points
		\item Twisted cubics through all 5 points
		\item Lines in the exceptionals $E_i$
	\end{itemize}
\end{remark}

\begin{lemma} \label{lem:veroneseinnodalcubic}
	Let $V$ be a Veronese surface in $\PP^4$. The general cubic containing $V$ is a 10-nodal cubic.
\end{lemma}

\begin{proof}
	Let $\mathcal{C}$ denote the set of all 10-nodal cubics in $\PP^4$ and $\mathcal{V}$ the set of all Veronese surfaces in $\PP^4$. We look at the diagram
	\begin{equation} \label{diag:veroneseinnodalcubic}
		\begin{tikzcd}
			& P:= \{ (C,V) \in \mathcal{C} \times \mathcal{V} \;| \; V \subset C\} \arrow[dl,rightarrow,"\pi_1"] \arrow[dr,rightarrow,"\pi_2"] & \\
			\mathcal{C} & & \mathcal{V},
		\end{tikzcd}
	\end{equation}
	where $\pi_1$ and $\pi_2$ are the first and second projection respectively. Using a dimension argument we want to conclude. By Remark \ref{rem:numberofveronesesurfacesinP4} we know that there are exactly $\text{PGL}_5/\text{PGL}_2$ Veronese surfaces in $\PP^4$ which is of dimension 21. 

	By \cite{dolgachevNodalCubics} there is up to automorphism of $\PP^4$ exactly one 10-nodal cubic $C$ and any automorphism fixing the cubic would have to send the nodes onto one another. However looking at the classical model of the 10-nodal cubic in $\PP^5$
	\begin{align*}
		\sum_{i=0}^{5} x_i = 0 \quad \sum_{i=0}^{5}x_i^3 = 0,
	\end{align*}
	we find that six of the nodes in $\PP^4$ are in general position. Thus any automorphism of $\PP^4$ fixing these points would have to be the identity morphism. This leaves a finite subgroup $G$ of automorphisms of $\PP^4$ fixing $C$ and therefore giving us a bijection between $\text{PGL}_5/G$ and all 10-nodal cubics in $\PP^4$, which implies that $\mathcal{C}$ is of dimension 24.

	Let $p_1,\ldots,p_5 \in \PP^3$ be in general position. Using the map $\PP^3 \dashrightarrow \PP^4$ given by the linear system $|2H-E_1-\ldots-E_5|$ whose image is the 10-nodal cubic $C$, we can find a parametrization of all the Veronese surfaces contained in $C$. Namely these are the images of the planes in $\PP^3$ passing through none of the points $p_1,\ldots,p_5$(cf. \cite{dolgachevNodalCubics}){}. This gives us an open subset in the set of planes in $\PP^3$ which is therefore of dimension 3, meaning that per 10-nodal cubic there is a dimension 3 set of Veronese surfaces contained in it. Thus we can infer that $P$ is of dimension 27.

	Now, to conclude, we just need to look at the dimension of the fibers of $\pi_2$ in \ref{diag:veroneseinnodalcubic} and compare them with the linear system of cubics containing a fixed Veronese surface. We find both to be dimension 6 allowing us to conclude with the statement.
\end{proof}

\subsection{Degree 5 and 6}

\begin{lemma}
	Let $S$ be a smooth quintic elliptic scroll in $\PP^4$. Then $X$ has an extremal ray given by 3-secants to $S$, $X$ is Fano and the Sarkisov link is a birational map $\PP^4 \dashrightarrow \PP^4$ given by the cubics containing $S$ whose inverse has a quintic elliptic curve as base locus.
\end{lemma}

\begin{proof}
	See \cite[Theorem 6 (XI)]{MR3439695} and \cite[Theorem 3.3]{MR0987759}.
\end{proof}

\begin{lemma}
	Let $S$ be a Castelnuovo surface. Then $X$ has an extremal ray given by 3-secants to $S$, $X$ is Fano and the Sarkisov link is a birational map $\PP^4 \dashrightarrow V$ where $V$ is a smooth complete intersection of quadrics in $\PP^6$.
\end{lemma}

\begin{proof}
	See \cite[Theorem 6 (XII)]{MR3439695}.
\end{proof}

\begin{lemma}
	Let $S$ be a Bordiga surface. Then $X$ has an extremal ray given by 3-secants to $S$, the blowup $X$ is Fano and the Sarkisov link is to a Mori fiber space $X \rightarrow \PP^3$ which is a non equidimensional fibration whose general fibre is a $\PP^1$ and has 10 planes as 2-dimensional fibres.
\end{lemma}

\begin{proof}
	Using the description of $S$ via the isomorphism $\Bl_{p_1,\ldots,p_{10}}(\PP^2) \rightarrow S$ given by the linear system $|4H - \sum_{i=1}^{10} E_i|$ we can easily check that a general hyperplane section of $S$ gives us a curve of degree 6 and genus 3 in $\PP^3$. Then by \cite[Theorem 2.2]{MR0987759} this curve is the locus of a Cremona transformation of $\PP^3$ given by the cubics containing the curve. So we have the existence of 3-secants and since $S$ is the vanishing set of four cubics (see \cite[Thm. 2.14]{MR0719493}), these generate an extremal ray. Therefore we arrive at $f$ and $l-3f$ for the extremal rays on $X$ giving us by Kleiman's criterion that $X$ is Fano and the diagram
	\[
	\begin{tikzcd}
		& X \arrow[dl, rightarrow] \arrow[dr, rightarrow, "|3H-E|"] & \\
		\PP^4 \arrow[rr, dashrightarrow] & & \PP^3.
	\end{tikzcd}
	\]
	as the Sarkisov link.
	Using that on a general hyperplane section it holds $(3H-E)^3 \cdot H = 1$ as can be found in \cite{MR0892055}, we find that a general fibre is a line. However as seen in \cite[Ch.14]{Room_Geometry_of_determinantal_loci} this contraction is not equidimensional but has ten isolated 2-dimensional fibres which are planes.
\end{proof}

\begin{remark}
	More recently this example has been mentioned in \cite[Example 3]{Alzati_Russo_Some_extremal_contractions}.
\end{remark}

\section{Degree 7}

\begin{lemma}
	Let $S$ be a smooth surface of type \ref{item:7.1} as found in Thm. \ref{thm:degree7classification}. Then $X$ has an extremal ray given by 4-secants to $S$, $X$ is Fano and the Sarkisov link is a birational map $\PP^4 \dashrightarrow Y$ where $Y \subset \PP^{10}$ is a smooth linear section of $\mathbb{G}(1,5)$.
\end{lemma}

\begin{proof}
	See \cite[Theorem 6 (X)]{MR3439695}
\end{proof}

\begin{lemma}
	Let $S$ be a smooth surface of type \ref{item:7.2} as found in Thm. \ref{thm:degree7classification}. Then $X$ has an extremal ray given by the 3-secants to $S$, $X$ is Fano and the Sarkisov link is to a Mori fiber space $X \rightarrow \PP^2$ whose fibers are quadric surfaces.
\end{lemma}

\begin{proof}
	By \cite[Theorem 6]{okonek_degree_7_surfaces_1984} we know that $S$ is the blowup of a smooth complete intersection of three quadrics in $\PP^5$ along a point projected to $\PP^4$ from the very same point. Up to automorphism we can assume that the point is $p = [0:\ldots:0:1]$ and the complete intersection is given by three equations of the form
	\begin{align*}
		h_i = A_i x_5 + B_i
	\end{align*}
	where $A_i$ and $B_i$ are polynomials of degree 1 and 2 respectively in the variables $x_0,\ldots,x_4$. Then $S$ is the image of the projection
	\begin{align*}
		\PP^5 &\rightarrow \PP^4 \\ 
		[x_0:\ldots:x_5] &\mapsto [x_0:\ldots:x_4]
	\end{align*}
	which we can describe in terms of the $A_i$ and $B_i$, namely $S = \{ f_i = 0 | i = 1,2,3 \}$, where
	\begin{align*}
		f_1 = A_2B_3-A_3B_2 && f_2 = A_3B_1 - A_1 B_3 && f_3 = A_1 B_2 - A_2 B_1
	\end{align*}
	are the minors of the matrix
	\[
	M = \begin{pmatrix}
		A_1 & A_2 & A_3 \\ 
		B_1 & B_2 & B_3 
	\end{pmatrix}.
	\]

	Thus $S$ is the intersection of three cubics and therefore the complete intersection of two of these cubics links $S$ to a degree two surface in $\PP^4$. Any line on this quadric surface, of which there are many, that is not contained in $S$ gives us a 3-secant to $S$. These generate an extremal ray of $X$ since $S$ is defined only by cubics thus restricting the intersection number of a curve with $S$ to three times its degree. From this it follows that the extremal rays for $X$ are $f$ and $l-3f$ and using once again Kleiman's ampleness criterion we find that $X$ is fano. 

	Furthermore the contraction of $l-3f$ leaves us with the diagram
	\[
	\begin{tikzcd}
		& X \arrow[dl, rightarrow] \arrow[dr, rightarrow, "|3H-E|"]& \\ 
		\PP^4 \arrow[rr, dashrightarrow, "\varphi"] & & \PP^2
	\end{tikzcd}
	\]
	where $\varphi$ is given by the cubics containing $S$. Up to automorphism we can choose $\varphi = [f_1:f_2:f_3]$. With this $\varphi$ we can write the blowup $X$ as
	\begin{align*}
		X = \left \{ (x,y) \in \PP^4 \times \PP^2 \, \middle | \, My = 0 \right \}.
	\end{align*}
	From this representation it is clear that the fiber of a $y \in \PP^2$ is given by the intersection of a hyperplane and quadric in $\PP^4$. Thus making $X \rightarrow \PP^2$ a quadric surface fibration.
\end{proof}

\begin{lemma}
	Let $S$ be a smooth surface of type \ref{item:7.3} as found in Thm. \ref{thm:degree7classification}. Then $X$ has an extremal ray given by the 4-secants to $S$, $X$ is Fano and the Sarkisov link is a birational map $\PP^4 \dashrightarrow Y \subset \PP^{16}$ given by the quartics passing through $S$, where $Y$ is singular along a line.
\end{lemma}

\begin{proof}
	By \cite[Theorem 6]{okonek_degree_7_surfaces_1984} we get the following resolution of the surface $S$
	\begin{align} \label{eq:resolutioncastelnuovodeg7}
		0 \rightarrow \mathcal{O}(-5)^2 \rightarrow \mathcal{O}(-2) \oplus \mathcal{O}(-4)^2 \rightarrow \mathcal{I}_S \rightarrow 0
	\end{align}
	which implies that $S$ is given by the intersection of a quadric $q$ and two quartics $f_1,f_2$. Furthermore $S$ is in liaison with a plane in the complete intersection of the quadric with one quartic. Any line in this plane intersects the other defining quartic in exactly 4 points, up to multiplicity, thus giving us the existence of 4-secants to $S$. Since the generators are of degree at most 4 there are no secants with higher intersection number if adjusted by degree. Thus the extremal rays on $X$ are given by $f$ and $l-4f$ from which by Kleiman's criterion follows that $X$ is Fano.

	Contracting from $X$ the ray $l-4f$ gives us the diagram
	\[
	\begin{tikzcd}
		& X \arrow[dl, rightarrow] \arrow[dr, rightarrow, "|4H-E|"] & \\ 
		\PP^4 \arrow[rr, dashrightarrow, "\varphi"] & & Y \subset \PP^{16}
	\end{tikzcd}
	\]
	where $\varphi$ is given by the quartics containing $S$. One possible representation would be
	\begin{align*}
		\varphi \colon & \PP^4 \dashrightarrow Y \subset \PP^{16} \\ 
		& x \; \; \mapsto [b_0q:\ldots:b_{14}q:f_1:f_2] 
	\end{align*}
	with $b_i$'s a basis of $\mathbb{C}[x_0,\ldots,x_4]_2$.	The map $\varphi$ contracts the quadric. More specifically, the planes in liaison with our surface $S$ are each contracted to a point. This becomes a $\PP^2$-fibration over the line $L = \{[0:\ldots :0:u:v]\}$. Thus by \cite[Main Theorem]{Takagi_3_1_contractions} we know that $\eta \colon X \rightarrow Y$ is the blowup of $Y$ along $L$. Furthermore $Y$ is smooth along L if and only if $\restr{\mathcal{O}_X(-E_{\eta})}{F} \simeq \mathcal{O}_{\PP^2}(1)$ where $E_{\eta}$ is the exceptional divisor of $\eta$ and $F$ is a fiber of $\restr{\eta}{E_{\eta}}:E_{\eta} \rightarrow L$. Which means that for a general line $l_F$ in the fiber $F$ we have $-E_{\eta} \, l_F = 1$ but we know that the lines in $F$ are of type $l-4f$. So if $Y$ were smooth then by ramification formula $-K_X = \eta^* (-K_Y) - 2 E_{\eta}$ and $1 = (l-4f)(-K_X) = (l-4f)(-2E_{\eta})$, which contradicts $l_F (-E_{\eta}) = 1$.  Thus we can conclude that $Y$ is singular along $L$.
\end{proof}	

\section{Degree 8}

We will only consider general members of the types \ref{item:8.1} through \ref{item:8.5}, since many of the arguments used to find secant curves rely on properties that need not appear in special cases.

For the following Lemma we use the duality between $N^1$ and $N_1$ as well as $\operatorname{Nef}(X)$ and $\overline{\operatorname{NE}(X)}$.

\begin{lemma} \label{lem:fliplemma}
	Let $X$ be a blowup of $\PP^4$ along a smooth surface $S$ such that $X$ is Fano. Let $l$ be the pullback of a general line not intersecting $S$ and $f$ a fibre of $E \rightarrow S$. Let $f$ and $c_r = al-bf$, with $a,b \in \ZZ_{>0}$, be the extremal rays of $\overline{\operatorname{NE}(X)}$, the closed cone of effective curves, such that the contraction of $c_r$ is small with flipping locus $F$. Let $\psi : X \dashrightarrow X^+$ be the flip of $F$. Let $c = \alpha l - \beta f$, with $\alpha, \beta \in \ZZ_{>0}$, be an irreducible curve that is maximal with respect to the condition $\frac{\beta}{\alpha} < \frac{b}{a}$ and let $D \equiv \beta H - \alpha E$ be an effective divisor in the class vanishing against $c$.
	\[
		\begin{tikzpicture}[>=stealth]
			\def\len{2.5}
			\def\vecA{90}   
			\def\vecB{-20}  
			\def\vecC{-50}  

			\fill[pattern=north west lines, pattern color=blue!60]
  				(0,0) -- (\vecA:\len) arc (\vecA:\vecB:\len) -- cycle;
  			\fill[pattern=north east lines, pattern color=red!60]
  				(0,0) -- (\vecB:\len) arc (\vecB:\vecC:\len) -- cycle;

			\draw[->, thick] (0,0) -- (\vecA:\len) node[above] {$f$};
			\draw[->, thick] (0,0) -- (\vecB:\len) node[right] {$c$};
			\draw[->, thick] (0,0) -- (\vecC:\len) node[below right] {$c_r$};
		\end{tikzpicture}
	\]
	If there is an irreducible curve in the class of $c$ that does not intersect $F$ and $D$ has no basepoints outside of $F$, then the strict transform $c^+$ of $c$ under $\psi$ is an extremal ray of $X^+$ with contraction given by $|kD^+|$ for some $k \in \ZZ_{>0}$.
\end{lemma}

\begin{proof}
	Since $\psi$ is an isomorphism outside of $F$ we know that $D^+$, the strict transform of $D$, can only have basepoints inside $F^+$. Now let $c_r^+$ and $\gamma$ be the two extremal rays of $\overline{\operatorname{NE}(X^+)}$, where $c_r^+$ is the flipped curve. We know that since $D . c_r < 0$ we have $D^+ . c_r^+ > 0$ and, due to the fact that a member of $c$ does not intersect $F$, it holds that $0 = D . c = D^+ . c^+$. So for the intersection with $\gamma$ there are three possibilities:
	\begin{enumerate}
		\item $D^+ . \gamma > 0$
		\item $D^+ . \gamma = 0$
		\item $D^+ . \gamma < 0$ .
	\end{enumerate}

	In the first case, $D^+$ would be an ample divisor which contradicts $D^+ . c^+ = 0$.

	In the third case, $\gamma$ would be contained in the base locus of $D^+$ i.e. in $F^+$. But by \cite[Thm. 1.1 + Cor. 1.2]{Kawamata_flips_on_smooth_fourfolds} we know that $X^+$ is smooth as well as all irreducible components of $F$ are isomorphic to $\PP^2$ and all irreducible components of $F^+$ are isomorphic to $\PP^1$ with all of them numerically equivalent. Thus $\gamma$ would be $c_r^+$ which is a contradiction to our assumption.

	So $D^+ . \gamma = 0$ and since $D^+$ is effective and not numerically equivalent to $0$ we find that $c^+ = \gamma$ by duality of $\operatorname{Nef}(X^+)$ and $\overline{\operatorname{NE}(X^+)}$.

	We finish by checking that a multiple of $D^+$ is basepoint free. Since $-K_{X^+} \cdot \gamma = -K_X \cdot c > 0$ and $-K_{X^+} \cdot c_r^+ < 0$ we find that for $\varepsilon > 0$ small enough it holds that $D^+ - \varepsilon K_{X^+}$ intersects positively against the two extremal rays, making it ample by Kleiman's criterion. Using the basepoint freeness theorem \cite[Thm. 7.32]{Debarre_Higher-dimensional_Algebraic_Geometry} we can conclude that there is a $k \in \ZZ_{>0}$ such that $k D^+$ is basepoint free.
\end{proof}

\begin{lemma}
	Let $M$ be a $n \times (n+1)$ matrix with linear entries in $\CC[x_0,\ldots ,x_n]$ and $\varphi \colon \PP^n \dashrightarrow \PP^n$ the determinantal map given by the $n$-minors of $M$. $\varphi$ is birational for a general choice of $M$.
\end{lemma}

\begin{proof}
	See \cite[(1869)]{CayleyRationalTransformation} or \cite[Proposition 2.1]{PanDeterminantielles} for a more recent proof.
\end{proof}

\begin{lemma} \label{lem:blowup_two_surfaces}
	Let $S_1, S_2 \subset \PP^4$ be two smooth surfaces that intersect along a smooth curve $C$. Then the diagram
	\[
		\begin{tikzcd}
			 & W \arrow[rightarrow]{dd} \arrow[rightarrow]{dl} \arrow[rightarrow]{dr} & \\
			 \mathrm{Bl}_{\tilde{S_2}} \mathrm{Bl}_{S_1} \arrow[rightarrow,swap]{dr}{\mathrm{small}} \arrow[rightarrow]{d} & & \mathrm{Bl}_{\tilde{S_1}} \mathrm{Bl}_{S_2} \arrow[rightarrow]{dl}{\mathrm{small}} \arrow[rightarrow]{d} \\
			 \mathrm{Bl}_{S_1} \arrow[rightarrow]{dr} & \mathrm{Bl}_{S_1 \cup S_2} \arrow[rightarrow]{d} & \mathrm{Bl}_{P_2} \arrow[rightarrow]{dl} \\
			 & \PP^4 &
		\end{tikzcd}
	\]
	commutes, where all the arrows are blowups except for the ones denoted small, they are small resolutions. Furthermore $\mathrm{Bl}_{S_1 \cup S_2}$ is singular along a curve isomorphic to $C$ and $W \rightarrow \Bl_{S_1 \cup S_2}$ is the blowup along the singular locus. Also the small contractions $\mathrm{Bl}_{\tilde{S_i}} \mathrm{Bl}_{S_j} \rightarrow \mathrm{Bl}_{S_1 \cup S_2}$ contract the strict transforms of the fibres of $\mathrm{Bl}_{S_j} \rightarrow \PP^4$ over $C$.
\end{lemma}

\begin{proof}
	Since the intersection is along a smooth curves and blowups are a local property, we can use local parameters to reduce this case to two planes $P_1$, $P_2$ intersecting along a line $L$. Since now the problem is symmetric we only need to verify one side of the diagram. \\Let $x = [x_0:\ldots:x_4]$ be the coordinates of $\PP^4$. Using $P_1 = \{ x_3 = 0 = x_4 \}$, $P_2 = \{ x_2 = 0 = x_4 \}$ and  $L = \{ x_2 = x_3 = x_4 = 0 \}$ we can check all the properties on charts.

	We will only need to look at the chart $U_0 = \{ x_0 \neq 0 \}$ for $\PP^4$ as the coordinate charts will be the same by permutation of variables or do not contain the intersection, in which case the diagram is one of isomorphisms and blowups along irreducible loci. On $U_0$ we can write
	\[
		\mathrm{Bl}_{P_1 \cup P_2}(U_0) = \{ (x,[u:v]) \in U_0 \times \PP^1 | ux_4 = vx_2x_3 \}
	\]
	since $P_1 \cup P_2 = V(x_2x_3,x_4)$ with
	\begin{align*}
		 U_0 &\dashrightarrow \mathrm{Bl}_{P_1 \cup P_2}(U_0) \\
		(x_1, \ldots , x_4) & \, \mapsto \, (x_1,\ldots,x_4)[x_2x_3:x_4].
	\end{align*}
	Clearly for $u \neq 0$ the blowup of $U_0$ along the union of the planes is smooth and for $\{ v \neq 0 \}$ we get $\mathbb{A}^1_{x_1} \times Q$ with $Q = \{ x_2x_3 - x_4u = 0 \} \subset \mathbb{A}^4$ a cone over $\PP^1 \times \PP^1$. Clearly this has a singular line at the vertex of $Q$. We now blowup along the singular locus, i.e. we only need to look at the chart $U_v = \{ v \neq 0 \} = \mathbb{A}^1 \times Q \subset \mathbb{A}^5$. We call $l = \{ (x_1,0,\ldots,0) \}$ the singular line and see that
	\[
		\mathrm{Bl}_l(U_v) = V_{\mathrm{Bl}_l(\mathbb{A}^5)}(X_2X_3 - X_4U)
	\]
	where $\mathrm{Bl}_l(\mathbb{A}^5) \subset \mathbb{A}^5_{x_1,\ldots,x_4,u} \times \PP^3_{X_2,X_3,X_4,U}$ has the usual relations. It is easy to verify that this is indeed smooth and therefore so is $W$ as the blowup of $\Bl_{P_1 \cup P_2}$. So the center part of the diagram holds and we can move on to the sides.

	Using once again the chart $U_0$ we can do the blowup along $P_1$ to find $\Bl_{P_1}(U_0) \subset \AF^4_{x_1,\ldots,x_4} \times \PP^1_{a,b}$ and $\tilde{P_2} = \{ x_2 = 0 = b \}$ with
	\begin{align*}
		U_0 & \dashrightarrow \Bl_{P_1}(U_0) \\
		(x_1,\ldots,x_4) & \, \mapsto \, (x_1,\ldots,x_4)[x_3:x_4].
	\end{align*}
	Now the choice of chart $U_a = \{ a \neq 0 \}$ for the blowup along $\tilde{P_2}$ is clear and we via the isomorphism
	\begin{align*}
		\AF^4 & \rightarrow U_a \\
		(x_1,x_2,x_3,b) & \mapsto (x_1,x_2,x_3,x_3b)[1:b]
	\end{align*}
	we can write $\Bl_{\tilde{P_2}}(U_a) \subset \AF^4_{x_1,x_2,x_3,b} \times \PP^1_{c,d}$ with
	\begin{align*}
		U_a & \dashrightarrow \Bl_{\tilde{P_2}}(U_a) \\
		(x_1,x_2,x_3,b) & \, \mapsto \, (x_1,x_2,x_3,b)[x_2:b].
	\end{align*}
	Now we have all the varieties appearing on the left side of the diagram and just need to verify the last two maps missing. We start with $W \dashrightarrow \Bl_{P_1}$
	\begin{align*}
		\Bl_l(U_v) && \rightarrow && U_0 && \dashrightarrow && \Bl_{P_1}(U_0) \\
		(x_1,x_2,x_3,x_4,u)[X_2,X_3,X_4,U] && \mapsto && (x_1,x_2,x_3,x_4) && \, \mapsto \, && (x_1,x_2,x_3,x_4)[x_3:x_4]
	\end{align*}
	with $[x_3:x_4] = [X_3:X_4] = [U:X_2]$ on $\Bl_l(U_v)$ it is clearly defined everywhere. Now assuming $U \neq 0$ (and similarly for $X_3 \neq 0$) in order to map to $U_a$ we can extend to $\Bl_{\tilde{P_2}}(U_a)$.
	We write $U_U$ for this chart and describe it via the isomorphism
	\begin{align*}
		\AF^4 & \rightarrow U_U \\
		(x_1,X_2,X_3,u) & \mapsto (x_1,X_2u,X_3u,X_2X_3u)[X_2:X_3:X_2X_3:1]
	\end{align*}
	so the map from $U_U$ to $\Bl_{\tilde{P_2}}(U_a)$ is
	\begin{align*}
		U_U 					& \dashrightarrow 		\Bl_{\tilde{P_2}}(U_a) \\
		(x_1,X_2,X_3,u)			& \, \mapsto \, 		(x_1,X_2u,X_3u,X_2)[u:1]
	\end{align*}
	which is a chart of the blowup of $\Bl_{\tilde{P_2}}(U_a)$ along $F = \{ x_3 = 0 = c \}$ (with the case of $X_3 \neq 0$ being the other). In particular $F$ is the strict transform of the fibration $U_a \rightarrow U_0$ over $L$. So $W \rightarrow \Bl_{\tilde{P_2}} \Bl_{P_1}$ is indeed the blowup along a surface.

	Last to check is now the map $\Bl_{\tilde{P_2}} \Bl_{P_1} \dashrightarrow \Bl_{P_1 \cup P_2}$, which on the critical charts is
	\begin{align*}
		\Bl_{\tilde{P_2}}(U_a) & \rightarrow \Bl_l(U_v) \\
		(x_1,x_2,x_3,b)[c:d] & \mapsto (x_1,x_2,x_3,bx_3)[x_2x_3:bx_3]
	\end{align*}
	so by $[x_2:b] = [c:d]$ on $\Bl_{\tilde{P_2}}(U_a)$ it is defined everywhere. On $U_d = \{ d \neq 0 \}$ this map becomes
	\begin{align*}
	 	\AF^4 \simeq U_d & \rightarrow \Bl_l(U_v) \\
	 	(x_1,x_3,b,c) & \mapsto (x_1,bc,x_3,bx_3)[c:1]
	\end{align*}
	which contracts $F$ to the singular line $l$. Furthermore the fibres of this map are exactly the fibres of $F$ over $L$. On $\{ c \neq 0 \}$ the map is an isomorphism onto its image and, using all the previous maps on charts, we have shown the statement.
\end{proof}

\begin{lemma} \label{lem:blowup_two_curves}
	Let $C_1,C_2 \subset \PP^4$ be two smooth curves that intersect cleanly. Then the diagram
	\[
		\begin{tikzcd}
			Y \colon = \Bl_{\Tilde{C_2}} \Bl_{C_1} \ar{d} \ar{dr}{\mathrm{small}} & \\
			X \colon = \Bl_{C_1} \ar{dr} & \Bl_{C_1 \cup C_2} \ar{d} \\
			& \PP^4
		\end{tikzcd}
	\]
	commutes, any arrow not denoted small is the corresponding blowup and $Y \rightarrow \Bl_{C_1 \cup C_2}$ is a small resolution contracting the strict transforms of the fibres over $C_1$ intersecting $\Tilde{C_2}$.
\end{lemma}

\begin{proof}
	Just like for the case of surfaces we can reduce this to the local case of two lines $L_1,L_2$ intersecting in a point, since the intersection between $C_1$ and $C_2$ is clean. Up to change of coordinates we can choose $L_1 = (x_1,x_2,x_3)$ and $L_2 = (x_1,x_2,x_4)$ making their intersection point $[1:0: \ldots :0]$. \\
	We will look at this on the chart $U_0 = \{ x_0 = 1 \} \simeq \AF^4$ as all other coordinate charts do not contain the intersection point. So we get
	\begin{align*}
		\Bl_{C_1 \cup C_2}(U_0) = \{ (x, [y_1:y_2:y_3]) \in \AF^4 \times \PP^2 \, | \, x_1y_2 = x_2y_1, x_1y_3 = x_3x_4y_1, x_2y_3 = x_3x_4y_2  \}
	\end{align*}
	which is singular along the line $(0,\ldots,0)[y_1:y_2:0]$, as well as
	\begin{align*}
		\Bl_{C_1}(U_0) = \{ (x, [a_1:a_2:a_3]) \in \AF^4 \times \PP^2 \, | \, x_ia_j = x_ja_i, \; \mathrm{with} \;  i,j \in \{ 1,2,3 \} \}
	\end{align*}
	with $\Tilde{C_2} = (a_1,a_2,x_4)$. Choosing $U_{a_3} = \{ a_3 = 1 \}$ we find that $U_{a_3} \simeq \AF^4_{a_1,a_2,x_3,x_4}$ and get
	\begin{align*}
		\Bl_{\Tilde{C_2}}(U_{a_3}) \subset \AF^4_{a_1,a_2,x_3,x_4} \times \PP^2_{A_1,A_2,X_4}
	\end{align*}
	with the usual relations. Now looking at the map
	\begin{align*}
		\Bl_{\Tilde{C_2}}(U_{a_3}) & \dashrightarrow \Bl_{C_1 \cup C_2}(U_0) \\
		(a_1,a_2,x_3,x_4),[A_1:A_2:X_4] & \, \mapsto \, (a_1x_3,a_2x_3,x_3,x_4)[A_1:A_2:X_4] 
	\end{align*}
	we see that it is basepoint free and a small contraction, since $\{ X_4 = 0 = x_3 \}$ is contracted onto the singular locus. In particular the strict transforms of fibres over $C_1$ intersecting $\Tilde{C_2}$ are contracted. So we are done since all the other charts do not contain the intersection point or $\Tilde{C_2}$.
\end{proof}

Another well know fact that will prove useful later is

\begin{lemma} \label{lem:blowup_along_codim_1_in_ODP}
	Let $T \subset \PP^4$ be a singular hypersurface with an isolated ordinary double point singularity in the point $p$. Let $S \subset T \subset \PP^4$ be a smooth surface containing $p$. \\
	Then the strict transform $\Tilde{T}$ of $T$ in the blowup of $\PP^4$ along $S$ is smooth above the point $p$. Furthermore the fibre over $p$ in $\Tilde{T} \rightarrow T$ is a $\PP^1$ i.e. it is a small resolution of the singularity at $p$.
\end{lemma}

\begin{proof}
	Since $S$ is smooth and of codimension 2 we can choose a regular system of local parameters $(t_1,t_2,t_3,t_4)$ around the point $p$ so that locally we have $S = \{ t_1 = 0, t_2 = 0 \}$. Let now $T$ be given locally by the equation $f$, then we can express $f$ using the local parameters. Since $T$ contains $S$ we know that $f \in (t_1,t_2)$ and because $T$ has an ODP at $p$ we also know that $f \in (t_1,t_2,t_3,t_4)^2$ with its quadratic part $f_2$ being a non degenerate quadric form. That is if $f = f_2 + f_3 + \ldots$ with $f_i$ the part of degree $i$, $f_2$ is a quadratic form in $\CC[t_1,t_2,t_3,t_4]_2$ of rank 4. Put together we can write $f = at_1 + bt_2$ with $a,b \in (t_1,\ldots,t_4)$ such that 
	\[
		f_2 = L_a t_1 + L_b t_2 = (\alpha_1 t_1 + \ldots \alpha_4 t_4) t_1 + (\beta_1 t_1 + \ldots \beta_4 t_4) t_2 
	\]
	where $L_a,L_b$ are the linear parts of $a,b$ and $\alpha_i,\beta_i \in \CC$. In particular, notice that $f_i \in (t_1,t_2) \forall i \geq 2$. \\
	Using the local parameters we will now do the blowup along $S$. By the regular affine blowups of linear subspaces get that locally
	\[
		\Bl_S = \{ ((t_1,\ldots,t_4)[u_1:u_2]) \in \AF^4 \times \PP^1 \, | \, t_1u_2 = t_2u_1 \}
	\]
	and $\Tilde{X} = \{ \Tilde{f} = 0 \} \subset \Bl_S$ where $\Tilde{f} = \Tilde{f_2} + \Tilde{f_3} + \ldots$ with $\Tilde{f_i}$ of bidegree $(i-1,1)$ in the variables $(t_1,\ldots,t_4)(u_1,u_2)$ since $f_2$ as a non-degenerate quadratic form is not contained in $(t_1,t_2)^2$. We notice that that the exceptional curve $(0,\ldots,0)[u_1:u_2]$ above $p$ is contained inside $\Tilde{X}$.

	Let us then write
	\[
		\tilde{f_2} = (\alpha_1 t_1 + \ldots \alpha_4 t_4) u_1 + (\beta_1 t_1 + \ldots \beta_4 t_4) u_2
	\]
	and check that $\{ \Tilde{f} \}$ has no singularities on the exceptional curve. Since the derivatives higher order terms of $\Tilde{f}$ will all vanish on the exceptional curve we need only consider the derivatives of $\Tilde{f_2}$. We get the equations
	\begin{align*}
		(\alpha_1 u_1 + \alpha_2 u_2) u_1 + (\beta_1 u_1 + \beta_2 u_2) u_2 = 0 \\
		\alpha_3 u_1 + \beta_3 u_2 = 0 \\
		\alpha_4 u_1 + \beta_4 u_2 = 0.
	\end{align*}
	and for the determinant of the quadratic form $f_2$
	\[
		\det M_{f_2} = \left ( \frac{\alpha_3 \beta_4 - \alpha_4 \beta_3}{4} \right )^2.
	\]
	By the non-degeneracy of $f_2$ the system
	\begin{align*}
		\alpha_3 u_1 + \beta_3 u_2 = 0 \\
		\alpha_4 u_1 + \beta_4 u_2 = 0
	\end{align*}
	has no solution in $\PP^1$. So $\Tilde{X}$ is indeed smooth along the exceptional curve over $p$.
\end{proof}

\subsection{Elliptic conic bundle}

\begin{lemma}
	Let $S$ be a smooth surface that is a general member of type \ref{item:8.1} as found in Thm. \ref{thm:degree8classification}(a smooth elliptic conic bundle). Then $X$ has an extremal ray given by 8-secant conics to $S$, $X$ is Fano and the Sarkisov link is to a fibration $X \rightarrow Y \subset \PP^5$ whose general fibre is an $8$-secant conic and it has an isolated 2-dimensional fibre. Furthermore $Y$ is a threefold of degree $4$.
\end{lemma}

\begin{remark}
	Using Macaulay2 we can even see that this fibration is not equidimensional and has a 2-dimensional fibre $F$ over the singular point of $Y$ while a general fibre is an 8-secant conic. Furthermore $F$ is reducible and composed of two planes intersecting in a point. Therefore it is a non-toric relative picard rank 1 example for the case $\PP^2 \bullet \PP^2$ found in \cite{andreatta1996contractionssmoothvarieties} and \cite{kachi1995extremalcontractions4dimensionalmanifolds}. \\
	Yet we could not show that the general case would have a fibre of this exact type.
\end{remark}

\begin{remark}
	The Cremona transformation $\varphi_B$ that is used in the following proof can be contructed explicitly by taking a Veronese embedding of $\PP^2$ in $\PP^4$, picking a 3-secant line to it and then taking a conic on $\PP^2$ that contains only 2 of the intersection points and mapping it into $\PP^4$. Here is an example: \\
	We take the map
	\begin{align*}
		\PP^2_v \rightarrow \PP^4_x && [v_0:v_1:v_2] \mapsto [v_0^2:v_0v_1:v_0v_2+v_1^2:v_1v_2:v_2^2]
	\end{align*}
	and the 3-secant line $l = (x_0-x_4,x_1,x_3)$, which intersects in the points $[1:0:1:0:1]$, $[1:0:-1:0:1]$ and $[0:0:1:0:0]$. Then the conic $(v_0^2+v_1^2-v_2^2)$ in $\PP^2$ only contains two of these points and maps to the quartic curve $c_4$ in $\PP^4$. The union $B = l \cup c_4$ is then the basis of a Cremona transformation $\varphi_B$ whose inverse has a base locus comprised of a smooth quadric surface $Q_2$ and a cubic rational scroll $C_3$ that intersect along a smooth conic. (This can be checked using Macaulay2.)
\end{remark}

\begin{proof}
	By \cite{ADS_ellitptic_conic_bundle_syzygies} we know that $S$ is cut out by 6 quartics in $\PP^4$, so there can be at most $4d$-secants for $d$ the degree of the secant curve. In fact as we will show there are $8$-secant conics covering the entire space thus the extremal rays for the blowup $X$ will be $f$ and $l-4f$ making $X$ Fano by Kleiman's criterion.

	Following the construction in \cite{Ranestad_elliptic_conic_bundle_construction} we have a quintic ellitpic scroll $Q_5$, a Veronese surface $V_4$ linked to it in a $(3,3)$ complete intersection and a Cremona transformation
	\[
		\varphi_B \colon \PP^4 \dashrightarrow \PP^4 \, ,
	\]
	given by quadrics passing through $B$, under which, $S$ is the strict transform of $Q_5$. $\varphi_B$ has locus $B$, a reducible curve decomposed into a line $l$ on the fibration of $Q_5$ intersecting $V_4$ three times and $c_4$ a quartic curve contained in the Veronese that intersects $l$ in two points. Let
	\[
		\begin{tikzcd}
			W \ar{dd}{\pi} \ar{dr} \ar[dashrightarrow]{rr}{\mathrm{flop/iso}} & & W^+ \ar{dd} \ar{dl} \\
			& \Bl_{B} \arrow[rightarrow,swap]{dl} \arrow[rightarrow]{dr} & \\
			\PP^4 \arrow[dashrightarrow]{rr}{\varphi_B} && \PP^4
		\end{tikzcd}
	\] 
	where $W$ is the consecutive blowup along $l$ and $c_4$ and $W^+$ the consecutive blowup along the two components of the base locus $B'$ of $\varphi_B^{-1}$. The maps $W \rightarrow \Bl_{B}$ and $W^+ \rightarrow \Bl_{B'} = \Bl_{B}$ come from Lemmata \ref{lem:blowup_two_curves} and \ref{lem:blowup_two_surfaces} respectively. Since the maps from $W$ and $W^+$ to $\Bl_{B}$ are both small resolutions of the same singular locus and the contracted curves in both cases have intersection 0 with the respective canonical divisors, the map $W \dashrightarrow W^+$ is indeed either a flop or an isomorphism.

	We will call $E_1$ and $E_2$ the exceptionals in $W$ over $l$ and $c_4$ respectively and $F_1$ and $F_2$ the exceptionals in $W$ over the two components of the base locus for the inverse, which are contracted by $\varphi_B$. Now let $\eta \colon W \rightarrow \PP^4$ be the morphism that is the composition of $\pi$ and $\varphi_B$. Then by the construction in \cite{Ranestad_elliptic_conic_bundle_construction} we can find relations between $\pi^*(H),E_1,E_2$ and $\eta^*(H),F_1,F_2$ in the Picard group of $W$, which are the following:
	\begin{align*}
		\eta^*(H) 	& = 2 \pi^*(H) - E_1 - E_2 			& \pi^*(H) 	& = 3 \eta^*(H) - F_1 - F_2 \\
		F_1 		& = 2 \pi^*(H) - 2 E_1 - E_2 		& E_1 		& = \eta^*(H) - F_1 \\
		F_2 		& = 3 \pi^*(H) - E_1 - 2 E_2 		& E_2 		& = 4 \eta^*(H) - F_1 - 2 F_2
	\end{align*}
	These equalities come from the fact that $F_1$ comes from the union of curves intersecting $l$ and $c_4$ the same amount of times (counting multiplicities) and is a quadric hypersurface on the left as well as that $F_2$ comes from the secant variety to $c_4$ and is a cubic hypersurface on the left.

	A general rational $8$-secant conic $C$ to $S$, that does not intersect $F_1$ or $F_2$, would then have $C \cdot \pi^*(H) = 6$, $C \cdot E_1 = 2$ and $C \cdot E_2 = 8$ i.e. its pullback $C'$ under $\varphi_B$ is of degree 6 and intersects $l$ twice and $c_4$ 8-times. These points together with the original $8$ points of intersection with $S$ give us 18 points of intersection with $Q_5 \cup V_4$ which is a complete intersection of two cubics $g_3,h_3$. Using a parametrization of $C'$
	\begin{align*}
		f \colon \PP^1 & \rightarrow \PP^4 	&	[u:v] & \mapsto [f_0(u,v):\ldots:f_4(u,v)]
	\end{align*}
	where the $f_i$ are of degree 6. The pullbacks of $g_3$ and $h_3$ under this parametrization would then give us two polynomials of degree 18 each of which have the same 18 roots thus are the same up to a scalar. Therefore a linear combination of the cubics contains the curve $C'$.

	Since the linkage between the Veronese and a $Q_5$ can be done via general cubics containing $V_4$, and they are 10-nodal cubics as we have seen in Lemma \ref{lem:veroneseinnodalcubic}, we can assume that $g_3$ and $h_3$ are both 10-nodal cubics and therefore the general member of the pencil generated by them is also a 10-nodal cubic. These assumptions can be made because we consider a \emph{general} surface of type $Y_E'$. So we can assume that $C'$ is contained in a 10-nodal cubic $T$. Using the description of $T$ by the map
	\[
		\rho \colon \PP^3 \dashrightarrow T
	\]
	given by the quadrics through 5 points in general position, we can search for the existence of $C'$ in $\PP^3$.

	To start searching we will use the following notation. We name the five points $pt_1,\ldots,pt_5$ and call the exceptional divisor genrated by their blowups $E_1,\ldots,E_5$ respectively. $H$, by abuse of notation. will mean either the hyperplane in $\PP^3$ or its pullback in the blowup. Furthermore we know that $V_4$ pulls back to a hyperplane not intersecting any of the five points and $c_4$ is a conic lying inside it. $Q_5$ in $\PP^3$ is then a member of the linear system $|5H - 3E_1 - \ldots - 3E_5|$ and the line $l$ on it needs to be in one of the different classes of curves mapping to lines under $\rho$. Here $l$ needs to be a twisted cubic passing through all five points since no other line class can intersect a general plane (especially the preimage of the Veronese) three times.

	So we are looking for rational curves $C'$ in $\PP^3$ with the following properties,
	\begin{itemize}
	 	\item intersecting 8-times the conic representing $c_4$,
	 	\item intersecting 2-times the twisted cubic representing $l$ outside the 5 points $pt_i$ and
	 	\item intersecting $Q_5$ in 10 points (2 on the twisted cubic + 8 others).
	 \end{itemize} 
	 In particular since the conic is contained in a plane the curve $C'$ in $\PP^3$ needs to be of degree at least 8. We will show that there are indeed degree 8 rational curves that fulfil these conditions. A rational curve $C'$ in $\PP^3$ of degree 8 having double points in $pt_1,\ldots,pt_5$, intersecting the conic in 8 points and the twisted cubic in 2 points outside of $\{ pt_1,\ldots,pt_5 \}$ fulfills the required conditions. Using a dimension argument, we can see that they exist.
	 For this let 
	 \[
	 	\mathcal{M}_8 = \{ f \colon \PP^1 \rightarrow \PP^3 \, | \, f = [f_0:\ldots:f_3] \, \text{with} \, f_i \in \CC[u,v]_8 \}
	 \]
	 be the set of all rational curves of degree 8 in $\PP^3$, then the projective dimension of $\mathcal{M}_8$ is $4*9 - 3 - 1 = 32$ ($-3$ from the action of $\text{PGL}_2(\CC)$ on $\PP^1$). For each of the conditions we can now find their respective codimension in the set of these curves. Looking at
	 \begin{align*}
	 	\{ (f,a,b) \in \mathcal{M}_8 \times \PP^1 \times \PP^1 \, | \, f(a) = pt_i = f(b) \}
	 \end{align*}
	 which describes rational curves having a double point in $pt_i$ we see that it has codimension 6 in the space $\mathcal{M}_8 \times \PP^1 \times \PP^1$ and therefore codimension 4 in $\mathcal{M}_8$ after projection. Similarly for a curve $G$
	 \begin{align*}
	 	\{ (f,a) \in \mathcal{M}_8 \times \PP^1 \, | \, f(a) \in G \}
	 \end{align*}
	 is a codimension 2 set in the product since curves in $\PP^3$ are locally intersections of two equations (at least in their smooth points). Using the projection this yields a codimension of 1 in $\mathcal{M}_8$.
	 Adding up the codimensions we arrive at $32 - 5*4 - 8*1 - 2*1 = 2$ as the lower bound for the dimension of the space of rational curves that fulfill the necessary conditions to be mapped onto a 8-secant conic to $S$. In particular they cover the entirety of $\PP^3$.
	 So we have found curves that will map to 8-secant conics of $S$ under $\varphi_B$, which cover $T$. In the same way we find such curves covering any of the 10-nodal cubics containing $Q_5$ and $V_4$, which is the general member of the pencil of cubics.

	 So the union of all 4-secants to $S$ adjusted to degree is the entire space $\PP^4$. This implies that the contraction of the curves corresponding to the ray $l-4f$ will give us a fibration resulting in the diagram
	 \[
	 	\begin{tikzcd}
	 		& X \arrow[rightarrow]{dl} \arrow[rightarrow]{dr}{\eta} & \\
	 		\PP^4 \arrow[dashrightarrow]{rr} & & Y 
	 	\end{tikzcd}
	 \]
	 where $\eta$ is given by the linear system $|4H-E|$ and $Y$ is of strictly smaller dimension than $X$.
	 This agrees with the observation that
	 \begin{align*}
	 	(4H-E)^4 	&= 256 H^4 - 256 H^3 E + 96 H^2E^2 - 16HE^3 + E^4 \\ 
	 				&= 256 + 96*(-8) - 16 *(-40) + (-128) = 0,
	 \end{align*}
	 which tells us that the map is a fibration. We can also see that
	 \begin{align*}
	 	(4H-E)^3 \cdot H 	&= 64 H^4 - 48 H^3 E + 12 H^2E^2 - HE^3 \\
	 						&= 64 + 12*(-8) - (-40) = 8 \neq 0,
	 \end{align*}
	 so the general fibre has dimension 1. Furthermore we now know that the general fibre $F$ needs to be one of the found 8-secant conics, so we can calculate the degree of $Y$ by the formula
	 \[
	 	(4H-E)^3 \cdot H = \deg(Y) H \cdot F = \deg (Y) \deg(F) 
	 \]
	 which by $\deg(F) = 2$ implies $\deg(Y) = 4$.
	 However not every fibre is of dimension 1, since by \cite[Prop. 1.2]{Ranestad_elliptic_conic_bundle_construction} the surface contains one or two plane quartic curves. The planes containing them are inevitably spanned by 4-secant lines which are contracted under $|4H-E|$ and since these lines meet on the plane this gives us the existence of at least one 2 dimensional fibre.
\end{proof}

\subsection{Rational smooth surface with \texorpdfstring{$d = 8, g = 5$}{d = 8, g = 5}}

\begin{lemma} \label{lem:degenerate_determinantal_link}
	Let $S$ be a smooth surfaces that is a general member of type \ref{item:8.2} as found in Thm. \ref{thm:degree8classification}. Then $X$ has an extremal ray given by $5$-secant lines to $S$ and $X$ is weak Fano. After a flop on $X$ the Sarkisov link then is a birational map $\PP^4 \dashrightarrow \PP^4$ given by the maximal minors of a $4 \times 5$ matrix with linear entries. Moreover, the inverse is also of determinantal type and has a union of a cubic surface $C_3$ and a singular surface of degree 7 as its base locus. $C_3$ is either a cubic rational scroll or a cone over a twisted cubic.
\end{lemma}

\begin{remark}\label{rem:example_degenerate_determinantal}
	This is a degenerate case of the smooth degree $10$ case found in \cite[Theorem 6 (VI)]{MR3439695} in the sense that the surface $S$ is linked to a quadric surface $Q$ and a Bordiga surface in a complete intersection of two quartics. Furthermore the union of $S$ and $Q$ is a determinantal variety. An example for this would be the variety generated by the maximal minors of
	\begin{align*}
		\begin{pmatrix}
			x_1 	& 0 		& x_0 	& x_4 	& 0 \\
			x_3 	& x_1 		& x_2 	& x_0 	& x_4 \\
			-x_3 	& x_0-x_3 	& -x_2 	& -x_2 	& x_1 \\
			x_4 	& -x_2 		& x_4 	& 0 	& -x_3
		\end{pmatrix}
	\end{align*}
	which is made up of the smooth quadric surface $Q = \{ x_4 = 0, x_0 x_3-x_1 x_2 = 0 \}$ and a smooth surface of type \ref{item:8.2}. (This can be verified using Macaulay2).
\end{remark}

\begin{proof}
	By \cite{okonek_degree_8_surfaces_1986} we can describe $S$ as the embedding of the blowup of $\PP^2$ along 11 points via the linear system
	\begin{align*}
	 	|H| := |7L-2\sum_{i=1}^{10}E_i - E_{11}|
	 \end{align*} 
	into $\PP^4$. We notice that the image of $E_{11}$ under this embedding is a line and thus contained in three hyperplane sections. The pullback of any such hyperplane section gives us an element of the form $E_{11}+a$ where $a \in |H-E_{11}|$. Furthermore this also implies that $h^0(H-E_{11}) \geq 3$, as $S$ is not contained in any hyperplane. Taking now an element $b \in |H + E_{11}|$ we can define the map
	\begin{align} \label{eq:curveinquadricsurface}
	\begin{split}
	 	|H-E_{11}| &\rightarrow |2H| \\
	 	a &\mapsto a + b
	\end{split}
	\end{align}
	whose image is of projective dimension $\geq 2$ due to injectivity. Looking at the quadric hypersurfaces we get a map of the form
	\begin{align} \label{eq:quadricspulledback}
	 	\mathbb{C} [x_0,\ldots,x_4]_2 \mapsto H^0(2H)
	\end{align}
	via the pullback of the embedding. This map is injective since by \cite[Prop. 2.8]{okonek_degree_8_surfaces_1986} the surface is not contained in a quadric. To determine the codimension of the image we use Riemann-Roch for surfaces and the fact our surface is rational. We find that
	\begin{align*}
	 	h^0(2H) = 17 + h^1(2H).
	\end{align*}
	Due to \cite{MR972397} we know that $h^1(H) = 0 = h^2(H)$ so using the short exact sequence
	\begin{align*}
		0 \rightarrow \mathcal{O}_S(H) \rightarrow \mathcal{O}_S(2H) \rightarrow \mathcal{O}_H(2H) \rightarrow 0
	\end{align*}
	we arrive at $h^1(2H) = 0$ and
	\begin{align*}
		H^1(\mathcal{O}_S(2H)) & \simeq H^1(\mathcal{O}_H(2H)) \simeq H^0(K_H \otimes \mathcal{O}_H(-2H)) \\ 
		&= H^0(\restr{(K_S + H)}{H})- \restr{2H}{H}) = H^0(\restr{(K_S-H)}{H}) = 0
	\end{align*}
	where the last equality follows from $(K_S-H).H = -8 < 0$. So we have found that the dimension of $H^0(2H)$ is $17$ resulting in a codimension of 2 for the image of \eqref{eq:quadricspulledback}. Taking now the intersection of the images of \eqref{eq:quadricspulledback} and \eqref{eq:curveinquadricsurface} we see that it is non-empty by dimensions and there is an element $C \in |H-E_{11}|$ which is contained in the intersection of a hyerplane and quadric hypersurface. We can determine its degree $d$ and genus $g$ which come out to be $(g,d) = (4,7)$. If the quadric surface $Q$ containing $C$ is smooth then in $\PP^1 \times \PP^1$ the curve is of bidegree $(2,5)$ implying that $Q$ is spanned by $5$-secant lines to $S$. Since, as mentioned in the remark above, we have an example where this is the case and smoothness is an open condition, the general case will have a smooth $Q$. From this smoothness and the consequence that $Q$ is spanned by $5$-secant lines we can conclude that $Q$ needs to be contained in every quartic hypersurface containing $S$. Furthermore any curve not contained inside the quartics can intersect $S$ at most four times its degree.

	For a general choice of two such quartics we find a linkage between $S \cup Q$ and a smooth surface $B$ of degree 6. Since not being contained in a quadric is an open condition for surfaces and the example in Rem. \ref{rem:example_degenerate_determinantal} has a Bordiga surface, the only type of smooth surface in $\PP^4$ of degree 6 not contained in a quadric, linked to $S \cup Q$ we can conclude that the general case will be a link of this type. So our $B$ is a Bordiga surface.

	Furthermore, using this linkage and the resolution for $\mathcal{I}_B$
	\[
		0 \rightarrow \OO_{\PP^4}(-4)^3 \rightarrow \OO_{\PP^4}(-3)^4 \rightarrow \mathcal{I}_B \rightarrow 0
	\]
	we find by \cite[Ch. 3]{Peskine_Szpiro_Liaison_of_algebraic_varieties} that a resolution for $\mathcal{I}_{S \cup Q}$ is given by
	\[
		0 \rightarrow \OO_{\PP^4}(-5)^4 \rightarrow \OO_{\PP^4}(-4)^5 \rightarrow \mathcal{I}_{S \cup Q} \rightarrow 0.
	\]
	So we can conclude that $S \cup Q$ is indeed a determinantal variety.

	Now if we look at the blowup $X$ of $\PP^4$ along $S$ we see that because of the existence of 5-secant lines spanning $Q$ and $S \cup Q$ being cut out by quartics, we must have $l-5f$ as an extremal curve on $X$. So in particular $-K_X = 5H-E$ is nef, since $-K_X \cdot f = 1$ and $-K_X \cdot (l-5f) = 0$, and by Table \ref{tab:numericinvariants} also big, i.e. $X$ is weak Fano. Yet the contraction $|5H-E|$ of this curve class only contracts the strict transform $\tilde{Q}$ of $Q$, so it is a small contraction. Therefore we will need to proceed with a flop.

	We claim that a flop is enough to arrive at the link, so the diagramm will be
	\[
		\begin{tikzcd}
			X \arrow[dashrightarrow]{rr}{\mathrm{flop}} \arrow{d}{} && X^+ \arrow{d} \\
			\PP^4 \arrow[dashrightarrow]{rr}{\varphi} && \PP^4
		\end{tikzcd}
	\]
	where $X^+ \rightarrow \PP^4$ is an extremal contraction and $\varphi \colon \PP^4 \dashrightarrow \PP^4$ is given by the quartics through the surface. \\
	To show this we will start by using Lemma \ref{lem:blowup_two_surfaces} to find that the birational map
	\[
		Y \coloneq \Bl_{\tilde{Q}}(X) \rightarrow \Bl_{S \cup Q}
	\]
	is a morphism and, since the quartics containing our surface cut out $S \cup Q$, we know that $\Bl_{S \cup Q}$ is the graph of $\varphi$. So we have a diagram of the form
	\[
		\begin{tikzcd}
			Y \arrow[swap]{d}{\eta} \arrow{dr} & & \\
			X \arrow[swap]{d}{\pi} & \Bl_{S \cup Q} \arrow{dl} \arrow{dr} & \\
			\PP^4 \arrow[dashrightarrow]{rr}{\varphi} && \PP^4
		\end{tikzcd}
	\]
	where $\pi$ is the blowup along $S$ and $\eta$ the blowup along $\tilde{Q}$. In particular the map $\nu \colon Y \rightarrow \PP^4$ is a morphism and given by the complete linear system $|4H-E_S-E_Q|$, where $E_S$ is the strict transform of the exceptional divisor of $\pi$, $E_Q$ the exceptional divisor of $\eta$ and $H$ the pull back of a hyperplane on $\PP^4$.

	With a bit of abuse of notation we will also write $E_S$ for the exceptional divisor of $\pi$ and $H$ for the pullback of a hyperplane of $\PP^4$. Similarly we will do the same on the space of $1$-cycles, where $l$ will be the class of the pullback of a line not intersecting $S$ or $Q$ on $\PP^4$, $f_S$ the fibre class of $E_S \rightarrow S$ as well as its strict transform in $Y$ and $f_Q$ the fibre class of $E_Q \rightarrow \tilde{Q}$. This allows us to write
	\begin{align*}
		N^1(X) = \ZZ H \oplus \ZZ E_S && N_1(X) = \ZZ l \oplus \ZZ f_S
	\end{align*}
	and
	\begin{align*}
		N^1(Y) = \ZZ H \oplus \ZZ E_S \oplus \ZZ E_Q && N_1(Y) = \ZZ l \oplus \ZZ f_S \oplus \ZZ f_Q
	\end{align*}
	with intersections
	\begin{table}[H] \centering
		\begin{tabular}{c|c|c|c|}
					& $H$ 	& $E_S$ & $E_Q$	\\ \hline 
			$l$ 	& 1 	& 0 	& 0 	\\ \hline
			$f_S$ 	& 0 	& -1 	& 0 	\\ \hline 
			$f_Q$ 	& 0 	& 0 	& -1 	\\ \hline 
		\end{tabular}
	\end{table}
	Since $S$ and $Q$ intersect along a smooth curve of bidegree (2,5) we know that $\tilde{Q} \simeq Q \simeq \PP^1 \times \PP^1$. Let now $q_1,q_2 \subset \tilde{Q}$ be general fibres of the two rulings $\tilde{Q} \rightarrow \PP^1$ then they are
	\begin{align*}
		q_1 \sim l - 2 f_S && q_2 \sim l - 5 f_S
	\end{align*}
	up to permutation. \\ 
	From the ramification formula we have $K_Y = - 5H + E_S + E_Q$ which yields 
	\[
		K_{E_Q} = \restr{(K_Y + E_Q)}{E_Q} = \restr{(-5H + E_S + 2 E_Q)}{E_Q}
	\] 
	using adjunction. If we now consider the surface $W = \eta^{-1}(q_2)$, which is a $\PP^1$-bundle over $q_2 \simeq \PP^1$, i.e. a Hirzebruch surface $\FF_n$ for some $n \geq 0$. Observing that, as a bundle over one of the rulings of $\tilde{Q} \simeq \PP^1 \times \PP^1$, we have $W \cdot W = 0$ and therefore
	\[
		K_W = \restr{(K_{E_Q} + W)}{W} = \restr{K_{E_Q}}{W} = \restr{(- 5H + E_S + 2E_Q)}{W}.
	\]
	Let $s \subset W \simeq \FF_n$ be the class of the section of self intersection $-n$. Then $\eta(s) = q_2 \sim l - 5 f_S$ and
	\[
		s \sim l - 5 f_S + a f_Q
	\]
	for some integer $a \in \ZZ$. With $\Lambda \coloneq 4H - E_S - E_Q$ the pullback of a hyperplane section under $\nu$, we have $0 \leq s \cdot \Lambda = - 1 + a$, since $\nu$ is a morphism, which implies $a \geq 1$. Using the fact that $s \simeq \PP^1$, we can do the intersection $s^2 + s \cdot K_W = -2$ on $W$, so 
	\[
		-2 + n = s \cdot K_W = (l -5f_S + af_Q) \cdot (-5H + E_S + 2E_Q) = -2a
	\]
	which results in $a = 1$ and $n = 0$. Hence,
	\begin{align*}
		W \simeq \PP^1 \times \PP^1 && s \sim l - 5 f_S + f_Q  && s \cdot \Lambda = 0
	\end{align*}
	meaning that $s$ is contracted by $\nu$ and, since the $W$ cover $E_Q$, we can conclude that $E_Q$ is contracted. 

	Taking a point $p \in S \cap Q$ and considering its preimage in $X$ we find a fibre $f_p \sim f_S$ of the $\PP^1$-bundle $E_S \rightarrow S$ that intersects $\tilde{Q}$ in a point with multiplicity 1, since $S$ and $Q$ intersect cleanly. We write $u$ for the strict transform of $f_p$ in $Y$ and observe that $u \sim f_S - f_Q$ which implies that $u \cdot \Lambda = 0$. The curves of type $u$ are exactly the ones contracted by the map $Y \rightarrow \Bl_{S \cup Q}$ as stated in Lemma \ref{lem:blowup_two_surfaces}.

	We have now found two curve classes $s$ and $u$ contracted by $\nu$ which mapped to $X$ are $f_S$ and $l-5f_S$, the generators of the cone of curves. So the cone $\langle s, u \rangle$ is of dimension 2 and, since $\nu$ has relative Picard rank 2, it is the cone of curves contracted by $\nu$. As already mentioned, the contraction of the extremal class $u$ results in the map $Y \rightarrow \Bl_{S \cup Q}$, contracting the surface spanned by $u$ to a curve isomorphic to $S \cap Q$. By $s \cdot E_Q = - 1$ we know that all curves of class $s$ are contained in $E_Q$ and thus the contraction of $s$ results in $E_Q$ being contracted to a surface, since all $W \sim \PP^1 \times \PP^1$ are contracted to curves isomorphic to $\PP^1$. So the extremal contraction $Y \rightarrow X^+$ of $s$ is divisorial, then by \cite[Theorem 2.3]{Ando_extremal_contractions_of_higher_dim} $X^+$ is smooth and the map a blowup. So the two decompositions of $\nu$ are
	\[
		\begin{tikzcd}
			& Y \arrow{dl} \arrow{dr} & \\
			\Bl_{S \cup Q} \arrow{dr} & & X^+ \arrow{dl} \\
			& \PP^4 &
		\end{tikzcd}
	\]
	where $X^+ \rightarrow \PP^4$ is a divisorial contraction, since the map is of relative Picard rank 1 and both varieties are smooth. Furthermore this implies that $Y \rightarrow X^+$ induces the flop $X \dashrightarrow X^+$ giving us the desired diagram
	\[
		\begin{tikzcd}
			& Y \arrow{dr} \arrow{dl} & \\
			X \arrow[dashrightarrow]{rr}{\mathrm{flop}} \arrow{d} && X^+ \arrow{d} \\
			\PP^4 \arrow[dashrightarrow]{rr}{\varphi} && \PP^4
		\end{tikzcd}
	\]
	and we have found our link.

	We now prove that $E_Q$ is contracted to cubic scroll surface in $\PP^4$. \\
	Using the same argument for $Z \coloneq \eta^{-1}(q_1)$ as we used for $\eta^{-1}(q_2)$, we know that $Z \rightarrow q_1 \simeq \PP^1$ is a $\PP^1$-bundle making $Z$ a Hirzebruch surface $\FF_m$ for some $m \geq 0$. Since $E_Q \rightarrow \tilde{Q}$ is a $\PP^1$-bundle, $\tilde{Q} \simeq \PP^1 \times \PP^1$ and $Z$ a subbundle over a member of one of the two rulings we get $Z \cdot Z = 0$ in $E_Q$. By adjunction
	\[
		K_Z = \restr{(K_{E_Q}+Z)}{Z} = \restr{(-5H + E_S + 2E_Q)}{Z}
	\]
	so for the curve $t \subset Z \simeq \FF_m$ of selfintersection $-m$ which is of class $t \sim l - 2 f_S + b f_Q$ for some $b \in \ZZ$ we have
	\begin{align*}
		0 \leq t \cdot \Lambda = 2 + b && -2 + m = t \cdot K_Z = -3 - 2b.
	\end{align*}
	So we are left with two possiblities $b = -1, m = 1$ and $b = -2, m = 3$. For both cases, the general fibres $f$ of $\FF_n \rightarrow \PP^1$ are equivalent to $f_Q$ with $f_Q \Lambda = 1$ so they are sent to lines.

	If $m = 1$, then $t \cdot \Lambda = 1$ so $t$ is sent to a line and $\restr{\Lambda}{Z} \sim t + 2f$ on $Z$ making the image a surface, a smooth cubic scroll even, if the image is not contained in a hyperplane. This is the case in the example from Remark \ref{rem:example_degenerate_determinantal} so it will be the general case.

	If $m = 3$, then $t \cdot \Lambda = 0$ so $t$ is contracted to a point and $\restr{\Lambda}{Z} \sim t + 3f$ implying that the image is a cone over a twisted cubic.

	In both cases the image is a surface $C_3$ of degree $3$ and since the inverse of $\varphi$ as determinantal birational map is also a determinantal birational map we get that the base locus of the inverse is a union of $C_3$ with another surface of degree 7. This surface cannot be smooth since otherwise it would appear in our list.
\end{proof}

\begin{remark}
	\cite{li2017certainkequivalentbirationalmaps} studies flops in general and the one we found here is a standard flop.
\end{remark}

\begin{remark}
	The example in Remark \ref{rem:example_degenerate_determinantal} has $m = 1$ i.e. its inverse has a smooth cubic scroll inside its base locus. We have not managed to find an example where the other case appears.
\end{remark}

\subsection{Rational smooth surface with \texorpdfstring{$d = 8, g = 6$}{d = 8, g = 6}}

\begin{lemma}
	Let $S$ be a smooth surface that is a general member of type \ref{item:8.3} as found in Thm. \ref{thm:degree8classification}. Then $X$ has an extremal ray given by the $4$-secant lines to $S$, $X$ is Fano and the Sarkisov link is
	\[
		\begin{tikzcd}
			X \arrow[rightarrow]{d} \arrow[dashrightarrow]{r}{\mathrm{flip}} & X^+ \arrow[rightarrow]{d} \\
			\PP^4 \arrow[dashrightarrow]{r} & Y \subset \PP^9
		\end{tikzcd}
	\]
	where $\PP^4 \dashrightarrow Y \subset \PP^9$ is birational and given by the linear system $|7H - 2E|$.
\end{lemma}

\begin{proof}
	By \cite{okonek_degree_8_surfaces_1986} we know that $S$ is linked to a Veronese surface in a $(3,4)$ complete intersection. By Lemma \ref{lem:veroneseinnodalcubic} we know that for a general choice of $S$ the cubic $T$ is a 10-nodal cubic. So we can utilize the birational mapping $\PP^3 \dashrightarrow \PP^4$ that characterizes the cubic to look for secants. For this let $p_1,\ldots,p_5 \in \PP^3$ be points in general position and $\rho \colon \PP^3 \dashrightarrow \PP^4$ be given by the quadrics passing through all 5 points (i.e. the linear system $|2H-E_1-\ldots -E_5|$). Then, since the Veronese surfaces are the images of planes passing through none of the points $p_i$, we know that the pullback under $\rho$ of the quartic from the complete intersection splits into the preimage of the Veronese (i.e. $H$) and the preimage of $S$ (i.e. $7H - 4\sum_{i=1}^{5} E_i$). Using the characterization of lines on 10-nodal cubics found in \cite{dolgachevNodalCubics} we can search for 4-secant lines to $S$. The lines in $T$ can come from 4 different types of curves
	\begin{enumerate}
		\item Conics through three of the points $p_i,p_j,p_k$,
		\item Twisted cubics passing through all five points,
		\item Lines through one of the points $p_i$,
		\item Lines in the exceptional divisors $E_i$.
	\end{enumerate}

	For each of the these lines we can find the number of intersections with the Veronese and $S$. The lines in the exceptionals are the only ones which are 4-secants to $S$ and any irreducible curve not contained in an exceptional is the strict transform of a curve $\Gamma$ on $\PP^3$ where it can have at most $7 \, \text{deg}(\Gamma)$ intersection points with the preimage of $S$. Taking the image of $\Gamma$ in $\PP^4$ and dividing the number of intersections by the degree of the image we get
	\[
		\frac{\Gamma \cdot (7H-4\sum_{i=1}^{5}E_i)}{\Gamma \cdot (2H - \sum_{i=1}^{5}E_i)} = 4 -  \frac{\Gamma \cdot H}{\Gamma \cdot (2H - \sum_{i=1}^{5}E_i)} \leq 4 - \frac{\text{deg}(\Gamma)}{2 \, \text{deg}(\Gamma)} = \frac{7}{2},
	\]
	implying that any curve not contained in an exceptional divisor can intersect $S$, adjusted to degree, at most $3.5$-times and a general curve not passing through any of the exceptionals will achieve this bound. For example lines on $\PP^3$ passing through none of the points become 7-secant conics in $\PP^4$. So we know that $S$ has 4-secant lines allowing us to describe the second extremal ray on $X$ as $l-4f$, therefore $X$ is once again Fano and we arrive at the diagram
	\[
		\begin{tikzcd}
			& X \arrow[dr,rightarrow,"|4H-E|"] \arrow[dl,rightarrow] & \\
			\PP^4 \arrow[rr,dashrightarrow,"\varphi"] & & Z \subset \PP^8.
		\end{tikzcd}
	\]

	However here $|4H-E|$ contracts a variety of codimension 2 in $X$, namely the strict transforms of the $E_i$ making it a small birational contraction. So we do a flip and check that all the requirements of Lemma \ref{lem:fliplemma} are fulfilled.

	First we make the description of the strict transform $\Tilde{T}$ of $T$ more explicit. Using Lemma \ref{lem:blowup_along_codim_1_in_ODP} we see that $\Tilde{T}$ is smooth and has $\PP^1$ fibres over the nodes of $T$. So in particular $\Tilde{T} \rightarrow T$ is a small resolution. Since $\Bl_{p_1\ldots,p_5} \rightarrow T$ is another such small resolution, we get
	\[
		\begin{tikzcd}
			\Bl_{p_1,\ldots,p_5} \ar{dr}[swap]{\mathrm{small}} \ar[dashrightarrow]{rr}{\mathrm{flops/iso}} & & \Tilde{T} \ar{dl}{\mathrm{small}} \\
			& T &
		\end{tikzcd}
	\]
	where the top map is a composition of flops of the lines that pass through two points. Using the fact that every line in $E_i$ is a 4-secant line we know that $S \cap E_i$ must be a curve of degree 4, so the strict transforms of the $E_i$ in $X$ are disjoint since the intersections of two $E_i$ in $\PP^4$ are exactly the nodes. Furthermore the flops of $\Bl_{p_1,\ldots,p_5}$ are just blowups of a $\PP^1$ and then contraction of the exceptional in the other fibration. So a flop of a line connecting two $E_i$ would cause their strict transforms to meet along a line. Since this is not the case we know that $\Bl_{p_1,\ldots,p_5} \rightarrow \Tilde{T}$ is an isomorphism.

	Looking at $2l -7f$ we have found this curve class to fulfill the requirements of Lemma \ref{lem:fliplemma}, they span $\Tilde{T}$, a divisor, and a general curve does not intersect the flipping locus. So $D = 7H-2E$, as the divisor vanishing against $2l - 7f$, induces a divisorial contraction $|kD^+|$ on $X^+$ for some $k \in \ZZ_{>0}$ if its basepoints are contained inside the flipped locus.

	Since $7H-2E = H + 2(3H-E)$, $H$ is basepoint free and $|3H-E|$ only contains $\Tilde{T}$, we know that base points need to be inside $\Tilde{T}$. So restricting the linear system to $\Tilde{T}$ we can describe
	\[
		\Bl_{p_1,\ldots,p_5}(\PP^3) \rightarrow \tilde{T} \subset X \rightarrow Y 
	\]
	via a linear system on the blowup of $\PP^3$. Remembering that $S \sim 7H - 4E_1 - \ldots - 4E_5$ in $\Bl(\PP^3)$ we get
	\[
		7(2H - E_1 -\ldots -E_5) - 2(7H - 4E_1 - \ldots - 4E_5) = E_1 + \ldots + E_5
	\]
	which shows that the basepoints of $|7H-2E|$ need to lie in the flipping locus. Furthermore we get that the linear system has at least projective dimension 9 by $(4H-E) + (3H-E)$ giving us at least a contribution of 9 dimensions since $S$ has 9 different quartics cutting it out and the cubic being unique. The last dimension comes from the fact that $7H-2E$ restricted to $T$ is represented by an effective divisor $E_1 + \ldots + E_5$. Because $\psi$ is a pseudoisomorphism we can say the same about $|7H^+ - 2E^+|$. For the example in Remark \ref{rem:7H-2E_example} we find $\dim |7H-2E| = 9$ and since this is an open condition we know that the general case has the same dimension.

	So by the Lemma \ref{lem:fliplemma} we get that $|k(7H^+-2E^+)|$ is the extremal contraction on $X^+$ for some $k \in \ZZ_{>0}$. We claim that $k = 1$ is a possible choice by looking at the diagram
	\[
		\begin{tikzcd}
			& W \ar{dl}[swap]{\eta} \ar[dashrightarrow]{dr}{|7H-2E-F_1-\ldots-F_5|} & \\
			X \ar[dashrightarrow,swap]{rr}{|7H-2E|} && \PP^9
		\end{tikzcd}
	\]
	where $W \rightarrow X$ is the blowup along the $E_i$ and $F_i$ the exceptional divisors. The strict transform of $\Tilde{T}$ under this map is simply an isomorphism since we are blowing up something smooth in codimension 1. Outside of $\Tilde{T}$ the map $|7H-2E F_1-\ldots-F_5|$ is already basepoint free so we restrict to $\Tilde{T}$
	\begin{align*}
		\restr{(7H-2E-F_1-\ldots-F_5)}{\Tilde{T}} &= \restr{(7H-2E)}{\Tilde{T}} - \restr{(F_1 + \ldots F_5)}{\Tilde{T}} \\
		&= (E_1 + \ldots + E_5) - (E_1 + \ldots + E_5) = 0
	\end{align*}
	which is also basepoint free. Thus the map $W \rightarrow \PP^9$ is a morphism. By \cite[Thm. 1.1, Cor. 1.2]{Kawamata_flips_on_smooth_fourfolds} on smooth Fano varieties we know that the flip consists of a blow-up and blow-down, i.e.
	\[
		\begin{tikzcd}
			& W \ar{dr} \ar{dl}[swap]{\eta} & \\
			X \ar[dashrightarrow]{rr}[swap]{\mathrm{flips}} && X^+.
		\end{tikzcd}
	\]

	So it remains to check that $\nu \colon W \rightarrow \PP^9$ factors through $W \rightarrow X^+$. For this we look at a line $c = l-4f_S$ in an $E_i$. Then $Z \coloneq \eta^{-1}(c)$ is a $\PP^1$-bundle over $c \simeq \PP^1$, so a Hirzebruch surface. In particular on $F_i$ we have $Z \cdot Z = f_{E_i}$ since two lines on the plane $E_i$ intersect in a point. By ramification formula and two times adjunction we get
	\[
		K_Z = \restr{(-5H + E + F_i + \sum F_j)}{Z} + f_{E_i}.
	\]
	Now if we choose $s \subset Z \simeq \mathbb{F}_m$ to be the curve of selfintersection $-m$ and $\Lambda \coloneq 7H - 2E - F_1 - \ldots - F_5$, then $s \sim l - 4f_S + a f_{E_i}$ for some $a \in \ZZ_{\geq 0}$ and we get the equations
	\begin{align*}
		0 \leq s \cdot \Lambda = -1 + a \\
		-2 + m = s \cdot K_Z = -1 - 2a + s \cdot f_{E_i} = -2a,
	\end{align*}
	which implies that $a=1,m=0$. Therefore we have $Z \simeq = \PP^1 \times \PP^1$ and as a consequence $F_i \simeq \PP^1 \times \PP^2$. Now the class $s$ is one of the fibrations of $F_i$ and it has $s \cdot \Lambda = 0$ so is contracted by $\nu$, in particular $\langle 2l-7f_S, s \rangle$ is its cone of contracted curves. Since $W \rightarrow X^+$ is the contraction of $s$ we get that $\nu$ factors through it, i.e. there is a map $\rho \colon X^+ \rightarrow \PP^9$ such that the diagram
	\[
		\begin{tikzcd}
			W \ar{dr} \ar[bend right = 20]{ddr}[swap]{|\Lambda|} & \\
			& X^+ \ar{d}{\rho} \\
			& \PP^9
		\end{tikzcd}
	\]
	commutes. Clearly $\rho$ is the map of the linear system $|7H^+ - 2E^+|$, so we found the Sarkisov link diagram.
\end{proof}

\begin{remark} \label{rem:7H-2E_example}
	Using
	\begin{align*}
		c_3 & \coloneq x_1(x_1^2+x_0x_2+x_4^2)-x_3(x_0^2+x_3^2+x_2x_4) \\
		q_4 & \coloneq (x_2+x_3)(x_{2}x_{3}^{2}+x_{2}^{2}x_{4}+x_{1}x_{3}x_{4}-x_{0}x_{4}^{2})+(x_0+x_4)(x_{1}^{2}x_{2}+x_{0}x_{2}^{2}+x_{0}x_{1}x_{3}-x_{0}^{2}x_{4})
	\end{align*}
	for a complete intersection we find a Veronese surface and a rational surface of type \ref{item:8.3} such that $|7H - 2E|$ is of dimension 9. (This can be verified using Macaulay2.)
\end{remark}

\begin{remark}
	\cite{Sierra_Surfaces_whose_4-secant_lines_do_not_sweep_out_hypersurface} found that surfaces linked to the Veronese in a complete intersection of a cubic and quartic contain exactly 5 quartic plane curves. Our here found 4-secant lines and the planes they span are exactly these five planes.
\end{remark}

\begin{remark}
	\cite{Hoff_Le_Troung_Birational_maps_to_Mukai_fourfolds} also studies this birational transformation.
\end{remark}

\subsection{Blowup of minimal K3}

\begin{lemma}
	Let $S$ be a smooth surface that is a general member of type \ref{item:8.4} as found in Thm. \ref{thm:degree8classification}. Then $X$ has an extremal ray given by the $4$-secants to $S$, $X$ is Fano and the Sarkisov link is a birational map $\PP^4 \dashrightarrow V$ where $V \subset \PP^7$ is a smooth linear section of $\mathbb{G}(1,4) \subset \PP^9$.
\end{lemma}

\begin{proof}
	See \cite[Theorem 6]{MR3439695}.
\end{proof}

\subsection{Minimal elliptic surface}

\begin{lemma}
	Let $S$ be a smooth surface that is a general member of type \ref{item:8.5} as found in Thm. \ref{thm:degree8classification}. Then $X$ has an extremal ray given by the $4$-secants to $S$, $X$ is Fano, the 4-secant variety is of codimension 2 and the Sarkisov link is to a fibration over $\PP^1$:
	\[
		\begin{tikzcd}
			X \arrow[dashrightarrow]{r}{\mathrm{flip}} \arrow[rightarrow]{d} & X^+ \arrow[rightarrow]{d} \\
			\PP^4 \arrow[dashrightarrow]{ur} & \PP^1.
		\end{tikzcd}
	\]
\end{lemma}

\begin{remark}
	It is very easy to construct such a surface computationally. We choose a plane $P$ in $\PP^4$ and take two general enough cubics containing it. Then a surface of type $S$ is in liaison with $P$ in the complete intersection of these two cubics. Furthermore for a general example we have that the intersection $C = S \cap P$ is a smooth curve.

	For a specific example we could take $P = \{ x_0 = 0 = x_1 \}$ and $c_1 = x_0(x_2^2+x_3^2+x_4^2)+x_1(x_1^2+x_2x_4), c_2 = x_0(x_0^2+x_3x_4)+x_1(x_2x_3+x_4^2)$ as cubics containing $P$. It is easy to verify with Macaulay2 that the other surface $S$ contained in the complete intersection is smooth and $C = S \cap P$ is as well.
\end{remark}

\begin{proof}
	By \cite[Proposition 2.6]{okonek_degree_8_surfaces_1986} we get
	\begin{align} \label{eq:resolutionYDdeg8}
		0 \rightarrow \mathcal{O}(-5)^2 \rightarrow \mathcal{O}(-3)^2 \oplus \mathcal{O}(-4) \rightarrow \mathcal{I}_S \rightarrow 0
	\end{align}
	as the resolution of the surface $S$. Thus $S$ is the intersection of two cubics $c_1,c_2$ and a quartic $q$. The complete intersection of the two cubics gives us a liaison between $S$ and a plane $P$. Any line in the plane not contained in $S$ intersects the quartic exactly four times with multiplicities, therefore giving us the existence of $4$-secants to $S$. Once again since the generators of $S$ are of degree at most 4, we cannot have secant lines with more intersections than 4. So the extremal rays on $X$ are $f$ and $l-4f$ which by Kleiman's criterion imply that $X$ is Fano. 

	Contraction of the ray $l-4f$ gives us the diagram
	\[
	\begin{tikzcd}
		& X \arrow[dl,rightarrow] \arrow[dr,rightarrow] & \\ 
		\PP^4 \arrow[rr,dashrightarrow,"\varphi"] && Y \subset \PP^{10}
	\end{tikzcd}
	\]
	where $\varphi$ is given by the quartics containing $S$. A possible representation is
	\begin{align*}
		\varphi \colon \PP^4 &\dashrightarrow Y \subset \PP^{10} \\ 
		x &\mapsto [x_0c_1:\ldots:x_4c_1:x_0c_2:\ldots:x_4c_2:q]
	\end{align*}
	which is clearly isomorphic on $c_1 \neq 0$ or $c_2 \neq 0$. So $X \rightarrow Y$ is a small birational contraction and we need to use a flip.

	So we look at $l-3f$ and $D := 3H-E$ as candidates for the extremal contraction after the flip. In fact any curve not contained in $P$ (or $S$) can intersect the surface at most three times its degree. By \cite[Theorem 0.2]{Aure_trisecants} we know that such curves exist and furthermore that the trisecant lines of $S$ span the entirety of $\PP^4$. Any such line not contained in $P$ intersects $S \cup P$ only in three points, since the complete intersection is cut out by two cubics, and all the intersection points lie on $S$. So the strict transform of any trisecant line to $S$, that is not contained in $P$, does not intersect the strict transform of $P$ after the blowup, even if it did before. We therefore have trisecant rays that are not intersecting $P$. To find that the basepoints of $D$ lie inside $P$ it is easy to check that the map induced by $|D|$ can be represented via
	\[
		\begin{tikzcd}
			X \arrow[rightarrow]{d} \arrow[dashrightarrow]{dr}{|D|} & \\
			\PP^4 \arrow[dashrightarrow,swap]{r}{x \mapsto [c_1:c_2]} & \PP^1
		\end{tikzcd}
	\]
	where the map $\varphi \colon \PP^4 \dashrightarrow \PP^1$ has basepoints along $S \cup P$. Since a for a general choice of $S$ we know that $S \cap P$ is smooth, we can use Lemma \ref{lem:blowup_two_surfaces} to see that the diagram
	\[
		\begin{tikzcd}
			Y \coloneq \Bl_{\Tilde{P}} \arrow{d}[swap]{\eta} \arrow{dr} & \\
			X \arrow[swap]{d}{\pi} & \Gamma \arrow{dr} \arrow{dl} \\
			\PP^4 \arrow[dashrightarrow]{rr}{\varphi} & & \PP^1
		\end{tikzcd}
	\]
	commutes, where $\Gamma$ is the graph of $\varphi$. So the map $\nu \colon Y \rightarrow \PP^1$ given by the linear system $\Lambda \coloneq |3H - E_S - E_P|$ is basepoint free, where $E_P$ is the exceptional divisor of the blowup $\eta$. Let $c \sim l - 4 f_S$ be a line class on $\Tilde{P}$. Then $W \eta^{-1}(c)$ is a $\PP^1$-bundle over $c \simeq \PP^1$ and therefore a Hirzebruch surface. We note that on $E_P$ we have $W \cdot W = f_P$ as two lines on $\Tilde{P} \simeq \PP^2$ intersect in exactly one point. Using the ramification formula and adjunction we get
	\begin{align*}
		K_Y &= -5H + E_S + E_P \\
		K_{E_P} &= \restr{(K_Y + E_P)}{E_P} = \restr{(-5H + E_S + 2 E_P)}{E_P} \\
		K_W &= \restr{(K_{E_P} + W)}{W} = \restr{(-5H + E_S + 2 E_P )}{W} + f_P.
	\end{align*}
	If we now take $s \subset W \simeq \FF_n$ to be the curve of selfintersection $-n$ then we know that $\eta(s) \sim l -4 f_S$ so
	\[
		s \sim l - 4 f_S + a f_P
	\]
	for some $a \in \ZZ$. Using the fact that $s \simeq \PP^1$ we get the following equations for $a$ and $n$:
	\begin{align*}
		0 &\leq \Lambda \cdot s = -1 + a \\
		-2 &\leq -2 + n = K_W \cdot s = -1 -2a + f_P \cdot s = -2a
	\end{align*}
	where the intersection $f_P \cdot s$ is on $W$, so equal to 1. We are left with $n = 0$ and $a = 1$ making $E_P \simeq \PP^2 \times \PP^1$ with cone of curves generated by $f_P$ and $s$. Since $Y \rightarrow \Gamma$ contracts the fibres $f_S-f_P$ intersect $\Tilde{P}$ we know that $\nu$ contracts the cone $\langle s,f_S-f_P \rangle$. 

	By \cite[Thm. 1.1,Cor. 1.2]{Kawamata_flips_on_smooth_fourfolds} the flip of $\Tilde{P}$ is just the blowup and then another contraction of the blown up locus, so we have that
	\[
		\begin{tikzcd}
			& Y \arrow[swap]{dl}{\eta} \arrow{dr}{\sigma} & \\
			X \arrow[dashrightarrow]{rr}{\psi} && X^+
		\end{tikzcd}
	\]
	is the flip, where $\sigma$ is the contraction of $s$. In particular 
	\[
		\begin{tikzcd}
			& Y \arrow{dl} \arrow{dr}{\sigma} & \\
			\Gamma \arrow{dr} & & X^+ \arrow{dl}{| \sigma_*(\Lambda) |} \\
			& \PP^1
		\end{tikzcd}
	\]
	commutes so	$D^+ = \sigma_*(\Lambda) = \psi_* (D)$ is basepoint free and we arrive at the diagram
	\[
		\begin{tikzcd}
			X \arrow[dashrightarrow]{r}{\mathrm{flip}} \arrow[rightarrow,swap]{d}{|H|} & X^+ \arrow[rightarrow]{d}{|D^+|} \\
			\PP^4 \arrow[dashrightarrow]{ur} \arrow[rightarrow]{d} & \PP^1 \arrow[rightarrow]{d} \\
			\{ pt \} & \{ pt \}
		\end{tikzcd}
	\]
	which is the Sarkisov link we were looking for.
\end{proof}

\printbibliography

@article {MR0719493,
    AUTHOR = {Okonek, Christian},
     TITLE = {Moduli reflexiver {G}arben und {F}l\"achen von kleinem {G}rad
              in {$\mathbb{P}\sp{4}$}},
   JOURNAL = {Math. Z.},
  FJOURNAL = {Mathematische Zeitschrift},
    VOLUME = {184},
      YEAR = {1983},
    NUMBER = {4},
     PAGES = {549--572},
      ISSN = {0025-5874,1432-1823},
   MRCLASS = {14J25 (14F05)},
  MRNUMBER = {719493},
MRREVIEWER = {Klaus\ Hulek},
       DOI = {10.1007/BF01161734},
       URL = {https://doi.org/10.1007/BF01161734},
}

@article {MR0892055,
    AUTHOR = {Katz, Sheldon},
     TITLE = {The {C}ubo-{C}ubic {T}ransformation of {$\mathbb{P}\sp{3}$} is {V}ery {S}pecial},
   JOURNAL = {Math. Z.},
  FJOURNAL = {Mathematische Zeitschrift},
    VOLUME = {195},
      YEAR = {1987},
    NUMBER = {2},
     PAGES = {255--257},
      ISSN = {0025-5874,1432-1823},
   MRCLASS = {14E07 (14J30)},
  MRNUMBER = {892055},
MRREVIEWER = {L.\ B\u adescu},
       DOI = {10.1007/BF01166461},
       URL = {https://doi.org/10.1007/BF01166461},
}

@article {MR0987759,
    AUTHOR = {Crauder, Bruce and Katz, Sheldon},
     TITLE = {Cremona transformations with smooth irreducible fundamental
              locus},
   JOURNAL = {Amer. J. Math.},
  FJOURNAL = {American Journal of Mathematics},
    VOLUME = {111},
      YEAR = {1989},
    NUMBER = {2},
     PAGES = {289--307},
      ISSN = {0002-9327,1080-6377},
   MRCLASS = {14E05 (14E07 14J25)},
  MRNUMBER = {987759},
MRREVIEWER = {Marino\ Palleschi},
       DOI = {10.2307/2374511},
       URL = {https://doi.org/10.2307/2374511},
}

@article {MR3439695,
    AUTHOR = {Alzati, Alberto and Sierra, Jos\'e{} Carlos},
     TITLE = {Special birational transformations of projective spaces},
   JOURNAL = {Adv. Math.},
  FJOURNAL = {Advances in Mathematics},
    VOLUME = {289},
      YEAR = {2016},
     PAGES = {567--602},
      ISSN = {0001-8708,1090-2082},
   MRCLASS = {14E05 (14N05)},
  MRNUMBER = {3439695},
MRREVIEWER = {M.\ Kh.\ Gizatullin},
       DOI = {10.1016/j.aim.2015.11.018},
       URL = {https://doi.org/10.1016/j.aim.2015.11.018},
}

@article{Blanc_2021,
   title={Quotients of higher-dimensional Cremona groups},
   volume={226},
   ISSN={1871-2509},
   url={http://dx.doi.org/10.4310/ACTA.2021.v226.n2.a1},
   DOI={10.4310/acta.2021.v226.n2.a1},
   number={2},
   journal={Acta Mathematica},
   publisher={International Press of Boston},
   author={Blanc, Jérémy and Lamy, Stéphane and Zimmermann, Susanna},
   year={2021},
   pages={211–318}
}

@incollection {MR726439,
    AUTHOR = {Mukai, Shigeru and Umemura, Hiroshi},
     TITLE = {Minimal rational threefolds},
 BOOKTITLE = {Algebraic geometry ({T}okyo/{K}yoto, 1982)},
    SERIES = {Lecture Notes in Math.},
    VOLUME = {1016},
     PAGES = {490--518},
 PUBLISHER = {Springer, Berlin},
      YEAR = {1983},
      ISBN = {3-540-12685-6},
   MRCLASS = {14J30 (14E35 14M20)},
  MRNUMBER = {726439},
MRREVIEWER = {Mary\ Schaps},
       DOI = {10.1007/BFb0099976},
       URL = {https://doi.org/10.1007/BFb0099976},
}

@article{Kuznetsov_2018,
   title={Hilbert schemes of lines and conics and automorphism groups of Fano threefolds},
   volume={13},
   ISSN={1861-3624},
   url={http://dx.doi.org/10.1007/s11537-017-1714-6},
   DOI={10.1007/s11537-017-1714-6},
   number={1},
   journal={Japanese Journal of Mathematics},
   publisher={Springer Science and Business Media LLC},
   author={Kuznetsov, Alexander G. and Prokhorov, Yuri G. and Shramov, Constantin A.},
   year={2018},
   month=feb, pages={109–185} 
}

@Book{hartshorne_algebraic_1977,
 Author = {Hartshorne, Robin},
 Title = {Algebraic geometry},
 FSeries = {Graduate Texts in Mathematics},
 Series = {Grad. Texts Math.},
 ISSN = {0072-5285},
 Volume = {52},
 Year = {1977},
 Publisher = {Springer, Cham},
 Language = {English},
 zbMATH = {3572315},
 Zbl = {0367.14001}
}

@article {okonek_degree_8_surfaces_1986,
    AUTHOR = {Okonek, Christian},
     TITLE = {Fl\"achen vom {G}rad {$8$} im {${\mathbb{P}}^4$}},
   JOURNAL = {Math. Z.},
  FJOURNAL = {Mathematische Zeitschrift},
    VOLUME = {191},
      YEAR = {1986},
    NUMBER = {2},
     PAGES = {207--223},
      ISSN = {0025-5874,1432-1823},
   MRCLASS = {14M07 (14F05 14J25)},
  MRNUMBER = {818665},
MRREVIEWER = {C.\ A. M. Peters},
       DOI = {10.1007/BF01164025},
       URL = {https://doi.org/10.1007/BF01164025},
}

@article {okonek_degree_7_surfaces_1984,
    AUTHOR = {Okonek, Christian},
     TITLE = {\"Uber {$2$}-codimensionale {U}ntermannigfaltigkeiten vom
              {G}rad {$7$}\ in {${\mathbb{P}}\sp{4}$}\ und {${\mathbb{P}}\sp{5}$}},
   JOURNAL = {Math. Z.},
  FJOURNAL = {Mathematische Zeitschrift},
    VOLUME = {187},
      YEAR = {1984},
    NUMBER = {2},
     PAGES = {209--219},
      ISSN = {0025-5874,1432-1823},
   MRCLASS = {14J10 (14J26 14J30 14M07)},
  MRNUMBER = {753433},
MRREVIEWER = {H.\ Lange},
       DOI = {10.1007/BF01161705},
       URL = {https://doi.org/10.1007/BF01161705},
}

@article {ADS_ellitptic_conic_bundle_syzygies,
    AUTHOR = {Abo, Hirotachi and Decker, Wolfram and Sasakura, Nobuo},
     TITLE = {An elliptic conic bundle in {$\mathbb{P}^4$} arising from a
              stable rank-{$3$} vector bundle},
   JOURNAL = {Math. Z.},
  FJOURNAL = {Mathematische Zeitschrift},
    VOLUME = {229},
      YEAR = {1998},
    NUMBER = {4},
     PAGES = {725--741},
      ISSN = {0025-5874,1432-1823},
   MRCLASS = {14J60},
  MRNUMBER = {1664785},
MRREVIEWER = {Jean-Marc\ Dr\'ezet},
       DOI = {10.1007/PL00004679},
       URL = {https://doi.org/10.1007/PL00004679},
}

@book {MR3444095,
    AUTHOR = {Cheltsov, Ivan and Shramov, Constantin},
     TITLE = {Cremona groups and the icosahedron},
    SERIES = {Monographs and Research Notes in Mathematics},
 PUBLISHER = {CRC Press, Boca Raton, FL},
      YEAR = {2016},
     PAGES = {xxi+504},
      ISBN = {978-1-4822-5159-3},
   MRCLASS = {14E07 (14J45 14J50 20B25)},
  MRNUMBER = {3444095},
MRREVIEWER = {I.\ Dolgachev},
}

@article {MR972397,
    AUTHOR = {Alexander, James},
     TITLE = {Surfaces rationnelles non-sp\'eciales dans {$\mathbb{P}^4$}},
   JOURNAL = {Math. Z.},
  FJOURNAL = {Mathematische Zeitschrift},
    VOLUME = {200},
      YEAR = {1988},
    NUMBER = {1},
     PAGES = {87--110},
      ISSN = {0025-5874,1432-1823},
   MRCLASS = {14J26 (14M07)},
  MRNUMBER = {972397},
MRREVIEWER = {Paltin\ Ionescu},
       DOI = {10.1007/BF01161747},
       URL = {https://doi.org/10.1007/BF01161747},
}

@incollection {dolgachevNodalCubics,
    AUTHOR = {Dolgachev, Igor},
     TITLE = {Corrado {S}egre and nodal cubic threefolds},
 BOOKTITLE = {From classical to modern algebraic geometry},
    SERIES = {Trends Hist. Sci.},
     PAGES = {429--450},
 PUBLISHER = {Birkh\"auser/Springer, Cham},
      YEAR = {2016},
      ISBN = {978-3-319-32994-9; 978-3-319-32992-5},
   MRCLASS = {14J25 (14J45)},
  MRNUMBER = {3776662},
MRREVIEWER = {Ciro\ Ciliberto},
       DOI = {10.1007/978-3-319-32994-9\_11},
       URL = {https://doi.org/10.1007/978-3-319-32994-9_11},
}

@article {PanDeterminantielles,
    AUTHOR = {Pan, Ivan},
     TITLE = {Les applications rationnelles de {$\mathbb{P}^n$}
              d\'eterminantielles de degr\'e{} {$n$}},
   JOURNAL = {An. Acad. Brasil. Ci\^enc.},
  FJOURNAL = {Anais da Academia Brasileira de Ci\^encias. Annals of the
              Brazilian Academy of Sciences},
    VOLUME = {71},
      YEAR = {1999},
    NUMBER = {3},
     PAGES = {311--319},
      ISSN = {0001-3765,1678-2690},
   MRCLASS = {14E07},
  MRNUMBER = {1715513},
MRREVIEWER = {Luciana\ Picco Botta},
}

@article{CayleyRationalTransformation,
    author = {Cayley, Arthur},
    title = {On the Rational Transformation between Two Spaces},
    journal = {Proceedings of the London Mathematical Society},
    volume = {s1-3},
    number = {1},
    pages = {127-183},
    year = {1869},
    issn = {0024-6115},
    doi = {10.1112/plms/s1-3.1.127},
    url = {https://doi.org/10.1112/plms/s1-3.1.127},
    eprint = {https://academic.oup.com/plms/article-pdf/s1-3/1/127/4316251/s1-3-1-127.pdf},
}

@article {Takagi_3_1_contractions,
    AUTHOR = {Takagi, Hiromichi},
     TITLE = {Classification of extremal contractions from smooth fourfolds
              of {$(3,1)$}-type},
   JOURNAL = {Proc. Amer. Math. Soc.},
  FJOURNAL = {Proceedings of the American Mathematical Society},
    VOLUME = {127},
      YEAR = {1999},
    NUMBER = {2},
     PAGES = {315--321},
      ISSN = {0002-9939,1088-6826},
   MRCLASS = {14E30 (14J35)},
  MRNUMBER = {1637436},
MRREVIEWER = {Marco\ Andreatta},
       DOI = {10.1090/S0002-9939-99-05114-X},
       URL = {https://doi.org/10.1090/S0002-9939-99-05114-X},
}

@article {Ando_extremal_contractions_of_higher_dim,
    AUTHOR = {Ando, Tetsuya},
     TITLE = {On extremal rays of the higher-dimensional varieties},
   JOURNAL = {Invent. Math.},
  FJOURNAL = {Inventiones Mathematicae},
    VOLUME = {81},
      YEAR = {1985},
    NUMBER = {2},
     PAGES = {347--357},
      ISSN = {0020-9910,1432-1297},
   MRCLASS = {14J40 (14E30)},
  MRNUMBER = {799271},
MRREVIEWER = {V.\ V.\ Shokurov},
       DOI = {10.1007/BF01389057},
       URL = {https://doi.org/10.1007/BF01389057},
}

@article {Ranestad_elliptic_conic_bundle_construction,
    AUTHOR = {Ranestad, Kristian},
     TITLE = {A geometric construction of elliptic conic bundles in {$\mathbb{
              P}^4$}},
   JOURNAL = {Math. Z.},
  FJOURNAL = {Mathematische Zeitschrift},
    VOLUME = {231},
      YEAR = {1999},
    NUMBER = {4},
     PAGES = {771--781},
      ISSN = {0025-5874,1432-1823},
   MRCLASS = {14J25 (14J60)},
  MRNUMBER = {1709495},
MRREVIEWER = {James\ E.\ Alexander},
       DOI = {10.1007/PL00004752},
       URL = {https://doi.org/10.1007/PL00004752},
}

@article {Kawamata_flips_on_smooth_fourfolds,
    AUTHOR = {Kawamata, Yujiro},
     TITLE = {Small contractions of four-dimensional algebraic manifolds},
   JOURNAL = {Math. Ann.},
  FJOURNAL = {Mathematische Annalen},
    VOLUME = {284},
      YEAR = {1989},
    NUMBER = {4},
     PAGES = {595--600},
      ISSN = {0025-5831,1432-1807},
   MRCLASS = {14J40 (14E30)},
  MRNUMBER = {1006374},
       DOI = {10.1007/BF01443353},
       URL = {https://doi.org/10.1007/BF01443353},
}

@article {Casagrande_Fano_fourfolds_and_flips,
    AUTHOR = {Casagrande, C.},
     TITLE = {Fano 4-folds, flips, and blow-ups of points},
   JOURNAL = {J. Algebra},
  FJOURNAL = {Journal of Algebra},
    VOLUME = {483},
      YEAR = {2017},
     PAGES = {362--414},
      ISSN = {0021-8693,1090-266X},
   MRCLASS = {14J45 (14E30 14J35)},
  MRNUMBER = {3649824},
MRREVIEWER = {Chen\ Jiang},
       DOI = {10.1016/j.jalgebra.2017.03.027},
       URL = {https://doi.org/10.1016/j.jalgebra.2017.03.027},
}

@article {Aure_trisecants,
    AUTHOR = {Aure, Alf Bj\o rn},
     TITLE = {The smooth surfaces in {${\mathbb{P}}^4$} without apparent triple
              points},
   JOURNAL = {Duke Math. J.},
  FJOURNAL = {Duke Mathematical Journal},
    VOLUME = {57},
      YEAR = {1988},
    NUMBER = {2},
     PAGES = {423--430},
      ISSN = {0012-7094,1547-7398},
   MRCLASS = {14J25 (14N10)},
  MRNUMBER = {962514},
       DOI = {10.1215/S0012-7094-88-05719-5},
       URL = {https://doi.org/10.1215/S0012-7094-88-05719-5},
}

@article{Blanc_Lamy_WeakFanoThreefoldsfromspaceCurve,
author = {Blanc, Jérémy and Lamy, Stéphane},
title = {Weak Fano threefolds obtained by blowing-up a space curve and construction of Sarkisov links},
journal = {Proceedings of the London Mathematical Society},
volume = {105},
number = {5},
pages = {1047-1075},
doi = {https://doi.org/10.1112/plms/pds023},
url = {https://londmathsoc.onlinelibrary.wiley.com/doi/abs/10.1112/plms/pds023},
year = {2012}
}

@article {Zikas_SarkisovLinksCubicSurface,
    AUTHOR = {Zikas, Sokratis},
     TITLE = {Sarkisov links with centre space curves on smooth cubic
              surfaces},
   JOURNAL = {Publ. Mat.},
  FJOURNAL = {Publicacions Matem\`atiques},
    VOLUME = {67},
      YEAR = {2023},
    NUMBER = {2},
     PAGES = {481--513},
      ISSN = {0214-1493,2014-4350},
   MRCLASS = {14E05 (14E07 14E30)},
  MRNUMBER = {4609009},
MRREVIEWER = {Justin\ Lacini},
       DOI = {10.5565/publmat6722301},
       URL = {https://doi.org/10.5565/publmat6722301},
}

@incollection {Aure_Ranestad_ClassificationDeg9,
    AUTHOR = {Aure, Alf Bj\o rn and Ranestad, Kristian},
     TITLE = {The smooth surfaces of degree {$9$} in {${\mathbb{P}}^4$}},
 BOOKTITLE = {Complex projective geometry ({T}rieste, 1989/{B}ergen, 1989)},
    SERIES = {London Math. Soc. Lecture Note Ser.},
    VOLUME = {179},
     PAGES = {32--46},
 PUBLISHER = {Cambridge Univ. Press, Cambridge},
      YEAR = {1992},
      ISBN = {0-521-43352-5},
   MRCLASS = {14J25 (14J10)},
  MRNUMBER = {1201373},
MRREVIEWER = {James\ E.\ Alexander},
       DOI = {10.1017/CBO9780511662652.004},
       URL = {https://doi.org/10.1017/CBO9780511662652.004},
}

@incollection {Ranestad_ClassificationDeg10,
    AUTHOR = {Ranestad, Kristian},
     TITLE = {Surfaces of degree {$10$} in the projective fourspace},
 BOOKTITLE = {Problems in the theory of surfaces and their classification
              ({C}ortona, 1988)},
    SERIES = {Sympos. Math.},
    VOLUME = {XXXII},
     PAGES = {271--307},
 PUBLISHER = {Academic Press, London},
      YEAR = {1991},
      ISBN = {0-12-612232-6},
   MRCLASS = {14C05 (14J10)},
  MRNUMBER = {1273383},
MRREVIEWER = {James\ E.\ Alexander},
}

@misc{andreatta1996contractionssmoothvarieties,
      title={On Contractions of smooth varieties}, 
      author={Marco Andreatta and Jarosław A. Wiśniewski},
      year={1996},
      eprint={alg-geom/9605013},
      archivePrefix={arXiv},
      primaryClass={alg-geom},
      url={https://arxiv.org/abs/alg-geom/9605013}, 
}

@misc{kachi1995extremalcontractions4dimensionalmanifolds,
      title={Extremal contractions from 4-dimensional manifolds to 3-folds}, 
      author={Yasuyuki Kachi},
      year={1995},
      eprint={alg-geom/9502023},
      archivePrefix={arXiv},
      primaryClass={alg-geom},
      url={https://arxiv.org/abs/alg-geom/9502023}, 
}

@book {EisenbudHarris3264,
    AUTHOR = {Eisenbud, David and Harris, Joe},
     TITLE = {3264 and all that---a second course in algebraic geometry},
 PUBLISHER = {Cambridge University Press, Cambridge},
      YEAR = {2016},
     PAGES = {xiv+616},
      ISBN = {978-1-107-60272-4; 978-1-107-01708-5},
   MRCLASS = {14-01 (14C15 14M15 14N10)},
  MRNUMBER = {3617981},
MRREVIEWER = {Arnaud\ Beauville},
       DOI = {10.1017/CBO9781139062046},
       URL = {https://doi.org/10.1017/CBO9781139062046},
}

@article {Catanese_Hulek_Rational_surfaces_containing_plane_curve,
    AUTHOR = {Catanese, F. and Hulek, K.},
     TITLE = {Rational surfaces in {$\mathbb{P}^4$} containing a plane curve},
   JOURNAL = {Ann. Mat. Pura Appl. (4)},
  FJOURNAL = {Annali di Matematica Pura ed Applicata. Serie Quarta},
    VOLUME = {172},
      YEAR = {1997},
     PAGES = {229--256},
      ISSN = {0003-4622},
   MRCLASS = {14J26 (14H45)},
  MRNUMBER = {1621167},
MRREVIEWER = {James\ E.\ Alexander},
       DOI = {10.1007/BF01782614},
       URL = {https://doi.org/10.1007/BF01782614},
}

@misc{Hoff_Le_Troung_Birational_maps_to_Mukai_fourfolds,
      title={Flexibility of Affine cones over Mukai fourfolds of genus $g\ge7$}, 
      author={Michael Hoff and Hoang Le Truong},
      year={2022},
      eprint={2208.09109},
      archivePrefix={arXiv},
      primaryClass={math.AG},
      url={https://arxiv.org/abs/2208.09109}, 
}

@article {Sierra_Surfaces_whose_4-secant_lines_do_not_sweep_out_hypersurface,
    AUTHOR = {Sierra, Jos\'e{} Carlos},
     TITLE = {Surfaces in {$\mathbb{P}^4$} whose 4-secant lines do not sweep
              out a hypersurface},
   JOURNAL = {C. R. Math. Acad. Sci. Paris},
  FJOURNAL = {Comptes Rendus Math\'ematique. Acad\'emie des Sciences. Paris},
    VOLUME = {351},
      YEAR = {2013},
    NUMBER = {15-16},
     PAGES = {623--625},
      ISSN = {1631-073X,1778-3569},
   MRCLASS = {14N05},
  MRNUMBER = {3119888},
MRREVIEWER = {Peter\ John\ Vermeire},
       DOI = {10.1016/j.crma.2013.09.016},
       URL = {https://doi.org/10.1016/j.crma.2013.09.016},
}

@article {Peskine_Szpiro_Liaison_of_algebraic_varieties,
    AUTHOR = {Peskine, C. and Szpiro, L.},
     TITLE = {Liaison des vari\'et\'es alg\'ebriques. {I}},
   JOURNAL = {Invent. Math.},
  FJOURNAL = {Inventiones Mathematicae},
    VOLUME = {26},
      YEAR = {1974},
     PAGES = {271--302},
      ISSN = {0020-9910,1432-1297},
   MRCLASS = {14M10},
  MRNUMBER = {364271},
MRREVIEWER = {G.\ Horrocks},
       DOI = {10.1007/BF01425554},
       URL = {https://doi.org/10.1007/BF01425554},
}

@misc{li2017certainkequivalentbirationalmaps,
      title={On certain K-equivalent birational maps}, 
      author={Duo Li},
      year={2017},
      eprint={1701.04054},
      archivePrefix={arXiv},
      primaryClass={math.AG},
      url={https://arxiv.org/abs/1701.04054}, 
}

@book {Debarre_Higher-dimensional_Algebraic_Geometry,
    AUTHOR = {Debarre, Olivier},
     TITLE = {Higher-dimensional algebraic geometry},
    SERIES = {Universitext},
 PUBLISHER = {Springer-Verlag, New York},
      YEAR = {2001},
     PAGES = {xiv+233},
      ISBN = {0-387-95227-6},
   MRCLASS = {14-02 (14E30 14Jxx)},
  MRNUMBER = {1841091},
MRREVIEWER = {Mark\ Gross},
       DOI = {10.1007/978-1-4757-5406-3},
       URL = {https://doi.org/10.1007/978-1-4757-5406-3},
}

@misc{Room_Geometry_of_determinantal_loci,
 author = {Room, T. G.},
 title = {The geometry of determinantal loci.},
 year = {1938},
 language = {English},
 howpublished = {{XXVIII} {{\(+\)}} 483 p. {Cambridge}, {University} {Press} (1938).},
 zbMATH = {2516780},
 JFM = {64.0693.04}
}

@article {Alzati_Russo_Some_extremal_contractions,
    AUTHOR = {Alzati, Alberto and Russo, Francesco},
     TITLE = {Some extremal contractions between smooth varieties arising
              from projective geometry},
   JOURNAL = {Proc. London Math. Soc. (3)},
  FJOURNAL = {Proceedings of the London Mathematical Society. Third Series},
    VOLUME = {89},
      YEAR = {2004},
    NUMBER = {1},
     PAGES = {25--53},
      ISSN = {0024-6115,1460-244X},
   MRCLASS = {14E05 (14E30 14M12 14N05)},
  MRNUMBER = {2063658},
MRREVIEWER = {Massimiliano\ Mella},
       DOI = {10.1112/S002461150401473X},
       URL = {https://doi.org/10.1112/S002461150401473X},
}

@article {Corti_1995_Sarkisov_program_3-dim,
    AUTHOR = {Corti, Alessio},
     TITLE = {Factoring birational maps of threefolds after {S}arkisov},
   JOURNAL = {J. Algebraic Geom.},
  FJOURNAL = {Journal of Algebraic Geometry},
    VOLUME = {4},
      YEAR = {1995},
    NUMBER = {2},
     PAGES = {223--254},
      ISSN = {1056-3911,1534-7486},
   MRCLASS = {14E05 (14E07 14E30 14E35)},
  MRNUMBER = {1311348},
MRREVIEWER = {Yuri\ G.\ Prokhorov},
}

@article {Hacon_McKernan_General_Sarkisov_Program,
    AUTHOR = {Hacon, Christopher D. and McKernan, James},
     TITLE = {The {S}arkisov program},
   JOURNAL = {J. Algebraic Geom.},
  FJOURNAL = {Journal of Algebraic Geometry},
    VOLUME = {22},
      YEAR = {2013},
    NUMBER = {2},
     PAGES = {389--405},
      ISSN = {1056-3911,1534-7486},
   MRCLASS = {14E30},
  MRNUMBER = {3019454},
MRREVIEWER = {Paul\ A.\ Hacking},
       DOI = {10.1090/S1056-3911-2012-00599-2},
       URL = {https://doi.org/10.1090/S1056-3911-2012-00599-2},
}

@article {Campo_Guerreiro_Paemurru_Blowups_of_degenerate_subvarieties,
    AUTHOR = {Campo, Livia and Duarte Guerreiro, Tiago and Paemurru, Erik},
     TITLE = {Blowups of smooth hypersurfaces, their birational geometry and
              divisorial stability},
   JOURNAL = {New York J. Math.},
  FJOURNAL = {New York Journal of Mathematics},
    VOLUME = {31},
      YEAR = {2025},
     PAGES = {1667--1689},
      ISSN = {1076-9803},
   MRCLASS = {14E30 (14J45 32Q20 32S45)},
  MRNUMBER = {5000479},
MRREVIEWER = {Kalyan\ Banerjee},
}
	
\end{document}